\documentclass[11pt]{amsart}
\usepackage[T1]{fontenc}
\usepackage[utf8]{inputenc}
\usepackage{lmodern}
\usepackage{microtype}
\usepackage{xcolor}
\usepackage{amsmath,amssymb,amsthm,mathtools}
\usepackage{enumitem}
\usepackage[margin=1in]{geometry}
\usepackage{hyperref}
\hypersetup{colorlinks=true,linkcolor=blue,citecolor=blue,urlcolor=blue}
\usepackage{mathrsfs}

\theoremstyle{plain}
\newtheorem{theorem}{Theorem}[section]
\newtheorem{lemma}[theorem]{Lemma}
\newtheorem{proposition}[theorem]{Proposition}
\newtheorem{corollary}[theorem]{Corollary}
\theoremstyle{remark}
\newtheorem{remark}[theorem]{Remark}

\newtheorem{example}[theorem]{Example}

\DeclareMathOperator{\rank}{rank}
\DeclareMathOperator{\diag}{diag}
\newcommand{\FF}{\mathbb{F}}
\numberwithin{equation}{section}

\newcommand{\J}{\mathcal{J}}
\newcommand{\Sp}{\mathcal{S}}
\newcommand{\A}{\mathcal{A}}
\newcommand{\R}{\mathcal{R}}
\newcommand{\QQ}{\mathbb{Q}}
\newcommand{\RR}{\mathbb{R}}

\newcommand{\C}{\mathbb{C}}

\DeclareMathOperator{\End}{End}
\DeclareMathOperator{\im}{im}
\DeclareMathOperator{\rad}{rad}
\DeclareMathOperator{\JMS}{JMS}
\DeclareMathOperator{\GL}{GL}
\DeclareMathOperator{\SL}{SL}

\hypersetup{
  pdftitle={Jordan multiplication semigroups and rigidity of spin factors},
  pdfauthor={Vedran Cifrek, Ilja Gogi\'{c} and Bartol Gulam},
  pdfsubject={Jordan multiplication semigroups and rigidity of spin factors}
}

\title[Jordan multiplication semigroups of spin factors]{Jordan multiplication semigroups and rigidity of spin factors}

\author{Vedran Cifrek}
\address{V.~Cifrek, University of Zagreb Faculty of Science, Department of Mathematics, Bijeni\v{c}ka 30, 10000 Zagreb, Croatia}
\email{vedran.cifrek@student.math.hr, vedrancifrek1@gmail.com}

\author{Ilja Gogi\'{c}}
\address{I.~Gogi\'c, University of Zagreb Faculty of Science, Department of Mathematics, Bijeni\v{c}ka 30, 10000 Zagreb, Croatia}
\email{ilja@math.hr, ilja.gogic@math.pmf.unizg.hr}

\author{Bartol Gulam}
\address{B.~Gulam, University of Zagreb Faculty of Science, Department of Mathematics, Bijeni\v{c}ka 30, 10000 Zagreb, Croatia}
\email{bartol.gulam@student.math.hr, bartolgulam2@gmail.com}

\date{\today}

\subjclass[2020]{Primary 17C55; Secondary 20M20, 17C50, 11E04, 39B52.}

\keywords{spin factors, Jordan multiplication semigroups, Jordan multiplicative maps, automatic additivity, quadratic forms, transvections}

\begin{document}

\begin{abstract}
Let $\mathcal{S}$ be the spin factor associated with a finite-dimensional symmetric bilinear space $(V,b)$ over a field $\mathbb{F}$ of characteristic different from $2$. The Jordan multiplication semigroup of $\mathcal{S}$ consists of all finite compositions of the maps $y\mapsto x\circ y$ on $\mathcal{S}$, where $x\in\mathcal{S}$ and $\circ$ is the Jordan product on $\mathcal{S}$. We determine this semigroup when $b$ is nondegenerate and $\dim V\ge2$. In particular, the semigroup contains all endomorphisms of determinant one and all those of rank at most two, and it coincides with the algebra of all $\mathbb{F}$-linear endomorphisms of $\mathcal{S}$ if and only if $\dim V=2$ or $\mathcal{S}$ contains a nontrivial idempotent. We also use the multiplication semigroup to study automatic additivity of Jordan multiplicative maps $\phi$ from $\mathcal{S}$ into arbitrary Jordan rings. The shifts $\phi-\phi(0)$ are additive for all such maps precisely when $b$ has rank at least two and either $b$ is nondegenerate or $\mathcal{S}$ contains a nontrivial idempotent. In this case, each shift is a Jordan ring homomorphism, which is either zero or injective when $b$ is nondegenerate. We further classify Jordan multiplicative maps between spin factors whenever the source form has rank at least two.
\end{abstract}

\maketitle

\section{Introduction}\label{sec:intro}

Given a vector space $W$ over a field $\FF$, let $\End_\FF(W)$ denote its algebra of $\FF$-linear endomorphisms. For an $\FF$-algebra $\A$, the left multiplications $y\mapsto xy$, $x,y\in\A$, generate a semigroup in $\End_\FF(\A)$ under
composition. In the associative case the left multiplications themselves form a semigroup. We turn to the nonassociative setting of Jordan algebras, where we seek to describe the corresponding semigroup and, in particular, to determine when it contains every linear endomorphism.

Assume henceforth that $\FF$ has characteristic different from $2$. A \emph{Jordan algebra} over $\FF$ is an $\FF$-vector space $\J$ with a commutative bilinear product $\circ$ satisfying the
\emph{Jordan identity}
\begin{equation}\label{eq:jordan-identity}
 x^2\circ(x\circ y)=x\circ(x^2\circ y),\qquad x,y\in\J,
\end{equation}
where $x^2:=x\circ x$. For $x\in\J$, the \emph{multiplier}
$J_x:\J\to\J$ is given by
\begin{equation}\label{eq:multiplier}
 J_x(y):=x\circ y,\qquad y\in\J.
\end{equation}
These multipliers generate the \emph{Jordan multiplication semigroup} of $\J$,
\[
 \JMS(\J):=\{J_{x_1}\cdots J_{x_k}:k\ge1,\
 x_1,\ldots,x_k\in\J\}\subseteq\End_\FF(\J).
\]
We call its elements \emph{multiplication words}. When $\J$ is unital, their linear span is the associative \emph{multiplication algebra} of $\J$~\cite[Part~II, \S\,1.6]{McCrimmon} (see also~\cite[\S\,2]{Jacobson49}). We say that $\JMS(\J)$ is \emph{full} if $\JMS(\J)=\End_\FF(\J)$. Every ideal of $\J$ is invariant under the multipliers and hence, whenever $\JMS(\J)$ is full, under every linear endomorphism of $\J$. Thus a nonzero unital Jordan algebra with full multiplication semigroup is simple.

Any associative $\FF$-algebra $\A$ becomes a Jordan algebra under the \emph{symmetrized product}
\begin{equation}\label{eq:special-product}
 x\bullet y:=\frac12(xy+yx),\qquad x,y\in\A.
\end{equation}
We denote the resulting Jordan algebra by $\A^+$. For a positive integer $n$, let $M_n(\FF)$ denote the algebra of $n\times n$ matrices over $\FF$.  In joint work with Kazalicki and Toma\v{s}evi\'c, the second author
proved that, for a nonzero finite-dimensional unital associative $\FF$-algebra $\A$, the semigroup $\JMS(\A^+)$ is full if and only if $\A\cong M_n(\FF)$ as $\FF$-algebras for some $n\ge1$~\cite[v2, Theorem~1.1]{GKT-JMS}. This raises the question of which other finite-dimensional simple Jordan algebras have full multiplication semigroups~\cite[v2, Remark~5.6]{GKT-JMS}.

We study this question for spin factors, the Jordan algebras associated with symmetric bilinear forms~\cite{Jacobson68} (see also \cite{FidelesMartino, McCrimmon}). More precisely, let $V$ be a finite-dimensional $\FF$-vector space with a symmetric bilinear form $b: V\times V\to\FF$. Write $m:=\dim V$ and let $q$ be the quadratic form given by $q(v):=b(v,v)$ for $v\in V$. The \emph{spin factor} $\Sp:=\Sp(V,b)$ is the Jordan algebra on $\FF1\oplus V$ with product
\begin{equation}\label{eq:spin-product}
 (\alpha1+u)\circ(\beta1+v):=(\alpha\beta+b(u,v))1+\alpha v+\beta u,
 \qquad \alpha,\beta\in\FF,\ u,v\in V.
\end{equation}
Here $1$ is the unit, and $\alpha$ and $u$ are the \emph{scalar part} and the \emph{vector part} of $\alpha1+u$, respectively. We write
\[
 \rad b:=\{v\in V:b(v,w)=0\text{ for every }w\in V\} \qquad \text{and}
 \qquad \rank b:=m-\dim\rad b
\]
for the \emph{radical} and rank of $b$, respectively. The form $b$ is \emph{nondegenerate} if $\rad b=\{0\}$. By the multiplication rule~\eqref{eq:spin-product}, $\rad b$ is a proper ideal of $\Sp$. For $m\ge2$, $\Sp$ is simple if and only if $b$ is nondegenerate~\cite[Part~II, Examples~3.3.1 and~3.3.3]{McCrimmon}.

The matrix theorem already gives fullness for the spin factor isomorphic to $M_2(\FF)^+$ (see Remark~\ref{remark:2x2}). For positive definite real spin factors with $m\ge2$, which occur in the classical classification of finite-dimensional formally real simple Jordan algebras~\cite{JvNW}, fullness was proved by the third author and Br\v{s}\v{c}i\'c in a student paper supervised by the second author~\cite[Theorem~4.45]{GulamBrscic}.  Their proof is given for the standard Euclidean form,  but the general positive definite case follows by choosing an orthonormal basis, since fullness is invariant under Jordan isomorphisms.

Our first main result determines $\JMS(\Sp)$ for nondegenerate $b$ and $m\ge2$ by characterizing its invertible elements in terms of their determinants and its singular elements in terms of their ranks. To state the result, let $\GL(W)$ denote the group of invertible $\FF$-linear endomorphisms of an $\FF$-vector space $W$. We write $\Gamma(\Sp):=\JMS(\Sp)\cap\GL(\Sp)$ for the invertible part of the semigroup and $q(V)$ for the set of values of $q$. For odd $m$, the determinant condition is expressed in terms of the \emph{quadratic norm} $N:\Sp\to\FF$ given by
\begin{equation}\label{eq:norm-form}
 N(\alpha1+v):=\alpha^2-q(v),\qquad \alpha\in\FF,\ v\in V.
\end{equation}
Writing $\FF^\times:=\FF\setminus\{0\}$, we put
\begin{equation}\label{eq:Delta}
 \Delta_N:=
 \begin{cases}
  \FF^\times,& m\text{ even},\\
  \langle N(x):x\in\Sp,\ N(x)\ne0\rangle,& m\text{ odd},
 \end{cases}
\end{equation}
where the angle brackets denote the subgroup generated in
$\FF^\times$.

\begin{theorem}\label{thm:main}
Let $\Sp:=\Sp(V,b)$ be a spin factor with $b$ nondegenerate and $m:=\dim V\ge2$. Put $\ell_q:=m$ if $1\in q(V)$ and $\ell_q:=2$ otherwise. Then
\begin{equation}\label{eq:JMS-exact}
 \JMS(\Sp)=\{A\in\GL(\Sp):\det A\in\Delta_N\}
 \cup\{A\in\End_\FF(\Sp):\rank A\le\ell_q\}.
\end{equation}
The group $\Gamma(\Sp)$ is normal in $\GL(\Sp)$, and the determinant induces the isomorphism $\GL(\Sp)/\Gamma(\Sp)\cong\FF^\times/\Delta_N$. This quotient is abelian of exponent at most two. In particular, if $m$ is even or $1\in q(V)$, then $\Gamma(\Sp)=\GL(\Sp)$.
\end{theorem}

By Lemma~\ref{lem:division}, $1\in q(V)$ if and only if $\Sp$ contains a nontrivial idempotent, that is, an element $e\in\Sp\setminus\{0,1\}$ with $e^2=e$. For products of idempotent elements in spin factors, see~\cite{GT-idempotents}.

\begin{corollary}\label{cor:fullness}
For arbitrary $b$, the semigroup $\JMS(\Sp)$ is full if and only if $b$ is nondegenerate and either $m\in\{0,2\}$ or $m\ge3$ and $\Sp$ contains a nontrivial idempotent.
\end{corollary}
The main step in the proof of Theorem~\ref{thm:main} is to show that $\JMS(\Sp)$ contains every determinant-one endomorphism of $\Sp$ (Proposition~\ref{prop:SL}). To this end, we first express the inverses of suitable multipliers as multiplication words (Lemma~\ref{lem:cycle-inverse}) and use them to construct elementary transvections on $\FF1\oplus U$ for nondegenerate two-dimensional subspaces $U\subseteq V$. The description of $\JMS(\Sp)$ then reduces to two problems (Lemma~\ref{lem:rank-determinant}): determining the possible determinants of invertible multiplication words (Proposition~\ref{prop:determinants}) and the largest rank attained by a singular multiplier (Lemma~\ref{lem:rank-spectrum}).

Our second task is to determine for which spin factors every Jordan multiplicative map $\phi$ into a Jordan ring becomes additive after subtracting $\phi(0)$. Here a \emph{Jordan ring} is an abelian group, possibly with torsion, equipped with a commutative biadditive product satisfying~\eqref{eq:jordan-identity}. For Jordan rings $\J$ and $\R$ with products $\diamond$ and $\circ$, respectively, a map $\phi:\J\to\R$ is \emph{Jordan multiplicative} if
\begin{equation}\label{eq:mult}
 \phi(x\diamond y)=\phi(x)\circ\phi(y),\qquad x,y\in\J.
\end{equation}
If $\phi$ is also additive, it is a \emph{Jordan ring homomorphism}. Subtracting $\phi(0)$ preserves Jordan multiplicativity by~\eqref{eq:shift}, so the problem reduces to zero-preserving maps.

A classical theorem of Martindale gives additivity for multiplicative bijections from prime associative rings with a nontrivial idempotent~\cite[Corollary]{Martindale}. Jordan analogues include results for ordered algebras~\cite{AyupovAdizovZhelyabin} and operator algebras~\cite{AnHou,JiLiu,Lu,Molnar}. Further criteria use decompositions with respect to idempotents~\cite{Ji}. For a recent survey of Jordan homomorphisms, see~\cite{BresarZelmanov}.

For finite-dimensional formally real simple Jordan algebras of dimension at least three (including positive definite real spin factors with $m\ge2$), Dolinar, Kuzma and Stopar showed that every nonconstant Jordan multiplicative self-map is a real-linear automorphism~\cite[Theorem~1.2]{DolinarKuzmaStopar} (see~\cite{JiSunChen} for earlier work assuming bijectivity and additivity on the scalar line). The Peirce-space method of Ferreira, Guzzo and Ferreira~\cite[proof of Theorem~2.1 and Corollary~4.2]{FerreiraGuzzoFerreira} gives additivity for Jordan multiplicative bijections from spin factors with $m\ge2$ and $1\in q(V)$ (see also the related criterion in~\cite{KawaiGuzzoFerreira}). Work on matrices includes the classification of Jordan multiplicative self-maps of full matrix algebras~\cite[Theorem~1.1]{GT-Aeq} and the study of injective Jordan multiplicative maps on complex structural matrix algebras~\cite{GT-LMA}. More recently, the second author, Kazalicki and Toma\v{s}evi\'c proved that $\phi-\phi(0)$ is additive for every Jordan multiplicative map $\phi$ from $M_n(\FF)^+$, $n\ge2$, into an arbitrary Jordan ring~\cite[v2, Theorem~1.1]{GKT-rigidity}. They also obtained the corresponding result for split octonion algebras with the symmetrized product and for positive definite real spin factors with $m\ge2$~\cite[v2, Examples~5.1 and~5.2]{GKT-rigidity}.

Our approach uses the fact that, for nondegenerate $b$ and $m\ge2$, $\JMS(\Sp)$ contains every endomorphism of rank at most two (Theorem~\ref{thm:main}). Consequently, any linearly independent pair in $\Sp$ can be sent to any prescribed pair by a multiplication word. We show that, for arbitrary $b$, the existence of a pair with this property is equivalent to automatic additivity of the shifted maps.

\begin{theorem}\label{thm:additivity}
Let  $\Sp:=\Sp(V,b)$ be a spin factor. The following conditions are equivalent:
\begin{enumerate}[label=\textup{(\roman*)}]
\item For every Jordan multiplicative map $\phi:\Sp\to\R$ into a Jordan ring $\R$, the shifted map $\phi-\phi(0)$ is additive.
\item Every Jordan multiplicative self-map $\psi:\Sp \to \Sp$ that vanishes at zero is additive.
\item $\rank b\ge2$, and either $b$ is nondegenerate or $1\in q(V)$.
\item There exist $x_0,y_0\in\Sp$ such that, for every pair $x,y\in\Sp$, there is a multiplication word $A\in\JMS(\Sp)$ sending $x_0$ to $x$ and $y_0$ to $y$.
\end{enumerate}
When these conditions hold, the pairs $(x_0,y_0)$ with the property in~\textup{(iv)} are precisely those independent modulo $\rad b$, that is, those whose cosets in $\Sp/\rad b$ are linearly independent. For any Jordan ring $\R$, a map $\phi:\Sp\to\R$ is then Jordan multiplicative if and only if it has the form
\[
 \phi(x)=e+\psi(x),\qquad x\in\Sp,
\]
where $e\in\R$ is idempotent and $\psi:\Sp\to\R$ is a Jordan ring homomorphism satisfying $e\circ\psi(x)=0$ for every $x\in\Sp$. Here $e=\phi(0)$, so the decomposition is unique. If $\psi\ne0$, then $\ker\psi$ is an $\FF$-linear subspace of $\rad b$. Every such subspace occurs as the kernel of a unit-preserving $\FF$-linear Jordan endomorphism of~$\Sp$.
\end{theorem}

Following~\cite[v2, Section~1]{GKT-rigidity}, we call $\Sp$ \emph{rigid} if $\JMS(\Sp)$ is full and condition~\textup{(i)} of Theorem~\ref{thm:additivity} holds. Hence,  by Corollary~\ref{cor:fullness}, $\Sp$ is rigid if and only if $b$ is nondegenerate and either $m=2$ or $m\ge3$ and $\Sp$ contains a nontrivial idempotent.

For nondegenerate $b$ and $m\ge2$, Theorem~\ref{thm:additivity} shows that every Jordan multiplicative map from $\Sp$ into a Jordan ring is constant or injective. The theorem also gives shifted additivity for some spin factors with degenerate $b$. For example, the form $b(x,y):=x_1y_1+x_2y_2$ on $\FF^3$ satisfies~\textup{(iii)}, since $\rank b=2$ and $q(1,0,0)=1$. In its spin factor, the projection that fixes $1$ and sets the third coordinate in $\FF^3$ to zero is a nonconstant Jordan endomorphism with kernel $\rad b=\FF(0,0,1)$.

The paper is organized as follows. Section~\ref{sec:prelim} collects the auxiliary results on symmetric
bilinear forms, multipliers of spin factors and linear semigroups. In Section~\ref{sec:semigroup} we prove Theorem~\ref{thm:main} and Corollary~\ref{cor:fullness}, and in Section~\ref{sec:additivity} we prove Theorem~\ref{thm:additivity} and classify Jordan multiplicative maps between spin factors. Finally, in Section~\ref{sec:fields} we characterize the fields over which every spin factor with nondegenerate $b$ and $m\ge2$ is rigid and describe the Jordan multiplication semigroups over the real and $p$-adic fields.

\section{Preliminaries}\label{sec:prelim}

Throughout, $\FF$ is a field of characteristic different from $2$, and $V$ is a finite-dimensional $\FF$-vector space with a symmetric bilinear form $b$. Put $m:=\dim V$ and $q(v):=b(v,v)$ for $v\in V$.

\subsection{Symmetric bilinear spaces}\label{subsec:forms}

When $b$ is nondegenerate and $m\ge2$, we shall use orthogonal decompositions of $V$ to express every determinant-one endomorphism of $\Sp$ as a multiplication word. We recall the facts about symmetric bilinear and quadratic forms needed for this construction (see~\cite[Chapter~I]{Lam}).

Since $\FF$ has characteristic different from $2$, symmetric bilinear forms and quadratic forms on an $\FF$-vector space are in one-to-one correspondence. In particular, $b$ is recovered from $q$ by \emph{polarization}:
\[
 b(u,v)=\frac12\left(q(u+v)-q(u)-q(v)\right),
 \qquad u,v\in V.
\]
If $b$ is nondegenerate, we also say that $q$ is \emph{nondegenerate}.

We say that a nonzero vector $v\in V$ is \emph{isotropic} for $q$ if $q(v) = 0$ and \emph{anisotropic} otherwise. The form $q$ itself is said to be \emph{isotropic} if it has an isotropic vector and \emph{anisotropic} otherwise. Further, we say that $q$ \emph{represents} $\lambda\in\FF$ if it takes the value $\lambda$, and we call $q$ \emph{universal} if it represents every scalar~\cite[Definition~4.2.17]{Voight}.

For $X\subseteq V$, its \emph{orthogonal complement} in $V$ is
\[
 X^\perp:=\{v\in V:b(v,x)=0\text{ for every }x\in X\}.
\]
We write $W^*$ for the dual of an $\FF$-vector space $W$. For $v\in V$, put $v^\perp:=\{v\}^\perp$ and $v^\flat:=b(v,\cdot)\in V^*$. Thus $\rad b=V^\perp$ and $v^\perp=\ker v^\flat$. A subspace $U\subseteq V$ is nondegenerate if the restriction of $b$ to $U$ is nondegenerate. We call a two-dimensional subspace of $V$ a \emph{plane}.

Every complement $U$ of $\rad b$ in $V$ is nondegenerate, since every vector in $U\cap U^\perp$ is orthogonal to $U\oplus\rad b=V$ and hence belongs to $U\cap\rad b=\{0\}$. Moreover, since $b(u,z)=q(z)=0$ for $u\in U$ and $z\in\rad b$, we have $q(u+z)=q(u)$ and hence $q(U)=q(V)$.

As usual, we say that a basis $(e_1,\ldots,e_m)$ of $V$ is \emph{orthogonal} if $b(e_i,e_j)=0$ for $1\le i,j\le m$ with $i\ne j$. In such a basis,
\[
 q\left(\sum_{i=1}^m\xi_i e_i\right)
 =\sum_{i=1}^m q(e_i)\xi_i^2,
 \qquad \xi_1,\ldots,\xi_m\in\FF.
\]

\begin{lemma}\label{lem:quadratic-facts}
Suppose that $b$ is nondegenerate.
\begin{enumerate}[label=\textup{(\alph*)}]
\item If $U\subseteq V$ is a nondegenerate subspace, then $V=U\oplus U^\perp$, and $U^\perp$ is nondegenerate. The space $V$ has an orthogonal basis of anisotropic vectors, and any anisotropic vector of $V$ can be extended to such a basis.
\item If $V$ contains an isotropic vector, then $q$ is universal.
\item If $m\ge2$, then $V$ has an orthogonal basis $(e_1,\ldots,e_m)$ of anisotropic vectors with $q(e_m)\ne1$.
\end{enumerate}
\end{lemma}

\begin{proof}
(a) Let $U\subseteq V$ be nondegenerate. The linear map $U\to U^*$, $u\mapsto b(u,\cdot)|_U$, is an isomorphism
by nondegeneracy and finite dimensionality. For each $v\in V$ there is therefore a vector $u\in U$ with $v-u\in U^\perp$.
Since $U\cap U^\perp=\{0\}$, we get $V=U\oplus U^\perp$. A vector of $U^\perp$ orthogonal to $U^\perp$ is orthogonal to both summands and hence is zero, so $U^\perp$ is nondegenerate.

The case $m=0$ is trivial, so assume $m\ge1$. Then $q$ cannot vanish identically, since polarization recovers $b$. For any anisotropic vector $v\in V$, the line $\FF v$ is nondegenerate. By the preceding argument, $V=\FF v\oplus v^\perp$, where $v^\perp$ is nondegenerate and has dimension $m-1$. Induction on $m$ gives an orthogonal basis of anisotropic vectors of $v^\perp$, which together with $v$ gives the required basis of $V$.

(b) Let $h\in V$ be isotropic. By nondegeneracy, choose $v\in V$ with $b(h,v)=1$ and put $k:=v-\tfrac12q(v)h$. Then $q(k)=0$ and $b(h,k)=1$. Thus $q(\tfrac12\lambda h+k)=\lambda$ for every $\lambda\in\FF$.

(c) Take an orthogonal basis $(e_1,\ldots,e_m)$ of anisotropic vectors as in (a). If $q(e_i)\ne1$ for some $i\in\{1,\ldots,m\}$, reorder the basis so that $e_i$ is last. Otherwise, replace $e_{m-1},e_m$ by $e_{m-1}-e_m,e_{m-1}+e_m$. They span the same plane, since the change of basis has determinant $2\ne0$, and are orthogonal to the preceding basis vectors. Moreover,
\[
 b(e_{m-1}-e_m,e_{m-1}+e_m)=0 \qquad \text{and}
\qquad
 q(e_{m-1}\pm e_m)=2\notin\{0,1\}.
\]
The new basis thus has the desired properties.
\end{proof}

Over finite fields we use the following classical fact~\cite[Chapter~IV, \S\,1.7, Proposition~4]{Serre} to determine the possible determinants of multiplication words.

\begin{lemma}\label{lem:finite-fields}
Suppose that $\FF$ is finite. Every two-dimensional nondegenerate quadratic form over $\FF$ is universal.
\end{lemma}

\subsection{Jordan inverses and multipliers}\label{subsec:spin}

We first characterize Jordan invertibility in terms of the norm and then compute the determinants and ranks of multipliers.

For $x:=\alpha1+u$ with $\alpha\in\FF$ and $u\in V$, we have
\begin{equation}\label{eq:quadratic}
 x^2\stackrel{\eqref{eq:spin-product}}{=}
 (\alpha^2+q(u))1+2\alpha u
 \stackrel{\eqref{eq:norm-form}}{=}2\alpha x-N(x)1.
\end{equation}
Since $J_1$ is the identity, $J_{x^2}=2\alpha J_x-N(x)J_1$ commutes with $J_x$. Thus the product~\eqref{eq:spin-product} satisfies the Jordan identity~\eqref{eq:jordan-identity}.

For $m=0$, the spin factor $\Sp=\FF1$ is simple. For $m=1$, choose a basis vector $e\in V$. The relation $e^2=q(e)1$
identifies $\Sp$ with $\FF[t]/(t^2-q(e))$ by sending $e$ to the class of the indeterminate $t$. The quotient is simple if and only if $t^2-q(e)$ is irreducible, that is, if $q(e)$ is not a square in $\FF$. In both cases $\Sp$ is associative.

In a unital Jordan algebra $\J$, a \emph{Jordan inverse} of $x\in\J$ is an element $y\in\J$ such that
\[
 x\circ y=1 \qquad \text{and} \qquad x^2\circ y=x.
\]
We call $\J$ a \emph{Jordan division algebra} if every nonzero element has a Jordan inverse. For the characterization of Jordan inverses and the norm criterion used below, see~\cite[Part~II, Example~6.1.6 and Lemma~6.1.7]{McCrimmon}.

\begin{lemma}\label{lem:division}
For $\alpha\in\FF$ and $v\in V$, the element $x:=\alpha1+v$ has a Jordan inverse if and only if $N(x)\ne0$. In that case its inverse is unique and is given by
\[
 x^{-1}:=N(x)^{-1}(\alpha1-v).
\]
The nontrivial idempotents of $\Sp$ are exactly the elements $\frac12(1+v)$ with $v\in V$ and $q(v)=1$.

Furthermore, if $b$ is nondegenerate, the following conditions are equivalent:
\begin{enumerate}[label=\textup{(\roman*)}]
\item $1\notin q(V)$;
\item the norm $N$ is anisotropic;
\item $\Sp$ is a Jordan division algebra;
\item $\Sp$ has no nontrivial idempotents.
\end{enumerate}
In particular, for arbitrary $b$, the algebra $\Sp$ is a Jordan division algebra if and only if $b$ is nondegenerate and $1\notin q(V)$.
\end{lemma}

\begin{proof}
If $y$ is a Jordan inverse of $x$, then
\[
 x=x^2\circ y\stackrel{\eqref{eq:quadratic}}{=}2\alpha1-N(x)y.
\]
If $N(x)=0$, this gives $x=2\alpha1$, so comparison with $x=\alpha1+v$ gives $\alpha=0$ and $v=0$. This contradicts $x\circ y=1$. Thus $N(x)\ne0$, and the displayed identity gives $y=N(x)^{-1}(\alpha1-v)$. Conversely, if $N(x)\ne0$, take $y:=N(x)^{-1}(\alpha1-v)$. Then
\begin{align*}
 x\circ y&\stackrel{\eqref{eq:spin-product}}{=}N(x)^{-1}(\alpha^2-q(v))1
 \stackrel{\eqref{eq:norm-form}}{=}1,\\
 x^2\circ y&\stackrel{\eqref{eq:quadratic}}{=}2\alpha1-N(x)y=x.
\end{align*}
For idempotents, comparison of the scalar and vector parts in $x^2=x$ gives
\[
 \alpha^2+q(v)=\alpha \qquad \text{and} \qquad (2\alpha-1)v=0.
\]
If $v=0$, then $x$ is $0$ or $1$. If $v\ne0$, the equations are equivalent to $\alpha=\tfrac12$ and $q(2v)=1$. This proves the asserted description of the nontrivial idempotents for arbitrary $b$ and, in particular, the equivalence of \textup{(i)} and \textup{(iv)}.

The inverse criterion gives \textup{(ii)} if and only if
\textup{(iii)} for arbitrary (possibly degenerate) forms $b$. If $q(v)=1$, then $1+v$ is nonzero and has norm zero, so \textup{(ii)} implies \textup{(i)}. For the converse, suppose that $b$ is nondegenerate and $1\notin q(V)$. By Lemma~\ref{lem:quadratic-facts}(b), $q$ is anisotropic. Now, if $N(\alpha1+v)=0$ and $\alpha\ne0$, then $q(\alpha^{-1}v)=1$, a contradiction. Hence $\alpha=0$, and $q(v)=0$ gives $v=0$. This proves \textup{(ii)}. For the final claim, $N(z)=0$ for every $z\in\rad b$, so anisotropy of $N$ also forces $b$ to be nondegenerate.
\end{proof}

For an $\FF$-vector space $W$, write $I_W$ for the identity operator and use $I$ when the space is clear. In the next lemma we identify $\FF1$ with $\FF$ and use column coordinates.  The corresponding matrix and determinant formulas over $\RR$ are given in~\cite[Proposition~4.20 and Corollary~4.21]{GulamBrscic}.

\begin{lemma}\label{lem:mult-op}
Let $m\ge2$, $\alpha\in\FF$, $u\in V$ and $x:=\alpha1+u\in \Sp$.
\begin{enumerate}[label=\textup{(\alph*)}]
\item Relative to $\Sp=\FF1\oplus V$, the multiplier $J_x$ defined in~\eqref{eq:multiplier} has block matrix
\begin{equation}\label{eq:J-matrix}
 J_x\stackrel{\eqref{eq:spin-product}}{=}
 \begin{bmatrix}\alpha&u^\flat\\u&\alpha I_V\end{bmatrix},
\end{equation}
where the lower-left block sends $\beta\in\FF$ to $\beta u$.
\item One has
\begin{equation}\label{eq:mult-determinant}
 \det J_x=\alpha^{m-1}N(x).
\end{equation}
\end{enumerate}
\end{lemma}

\begin{proof}
If $\alpha=0$, then the image of $J_x$ is contained in $\FF1+\FF u$ by~\eqref{eq:J-matrix}. Thus $\rank J_x\le2<m+1$, and both sides of~\eqref{eq:mult-determinant} vanish. If $\alpha\ne0$, subtract $\alpha^{-1}u^\flat$ times the second block row from the first. The new first block row is $(\alpha-\alpha^{-1}q(u),0)$, so
\[
 \det J_x=
 (\alpha-\alpha^{-1}q(u))\alpha^m
 \stackrel{\eqref{eq:norm-form}}{=}\alpha^{m-1}N(x).
\]

\end{proof} 

For $v\in V$, set
\begin{equation}\label{eq:normalized-multiplier}
 M_v:=J_{1+v}\in\JMS(\Sp).
\end{equation}
For $m\ge2$,
\begin{equation}\label{eq:normalized-det}
 \det M_v\stackrel{\eqref{eq:mult-determinant}}{=}N(1+v)
 \stackrel{\eqref{eq:norm-form}}{=}1-q(v),\qquad v\in V.
\end{equation}
An invertible multiplication word has only invertible factors. Thus the invertible multipliers generate $\Gamma(\Sp)$ as a semigroup. For singular multipliers, we determine the possible ranks by computing their kernels.

\begin{lemma}\label{lem:rank-spectrum}
Suppose that $b$ is nondegenerate and $m\ge2$. Let $x:=\alpha1+u\ne0$, where $\alpha\in\FF$ and $u\in V$.
\begin{enumerate}[label=\textup{(\alph*)}]
\item The operator $J_x$ is invertible if and only if $\alpha\ne0$ and $\alpha^2\ne q(u)$.
\item If $\alpha\ne0$ and $\alpha^2=q(u)$, then $\ker J_x=\FF(\alpha1-u)$ and $\rank J_x=m$.
\item If $\alpha=0$, then $\ker J_x=u^\perp$ and $\rank J_x=2$.
\end{enumerate}
The largest rank attained by a singular multiplication operator is $\ell_q$, as defined in Theorem~\ref{thm:main}.
\end{lemma}

\begin{proof}
Part (a) follows from~\eqref{eq:mult-determinant}. For $\beta\in\FF$ and $v\in V$, it follows from~\eqref{eq:J-matrix}
that $\beta1+v\in\ker J_x$ if and only if
\[
 \alpha\beta+b(u,v)=0\qquad\text{and}\qquad \beta u+\alpha v=0.
\]
In (b), the second equation gives $v=-\alpha^{-1}\beta u$. This satisfies the first equation for every $\beta$, since $q(u)=\alpha^2$. Hence the kernel is the line $\FF(\alpha1-u)$ and $J_x$ has rank $m$.

In (c), the second equation forces $\beta=0$ because $u\ne0$. The first equation then says that $v\in u^\perp$. Since $b$
is nondegenerate, $u^\flat\ne0$ and $u^\perp$ has dimension $m-1$. Thus $J_x$ has rank $2$.

A multiplier as in (b) can occur only if $q$ represents $1$, since $q(\alpha^{-1}u)=1$. Conversely, if $q(u)=1$ then $J_{1+u}$ has rank $m$ by (b). Part (c) gives rank $2$ in either case, and $J_0=0$. Thus, $\ell_q$ is the desired
maximum in both cases.
\end{proof}

Even in a Jordan division algebra $\Sp$ with $m\ge2$, a nonzero $v\in V$ has a singular multiplier. Indeed, $b$ is
nondegenerate by Lemma~\ref{lem:division}, so Lemma~\ref{lem:rank-spectrum}(c) gives $\rank J_v=2<m+1$.

\subsection{Gram matrices and adjoint operators}

We use the Gram matrix of a bilinear form to show that, when $b$ is nondegenerate, $\JMS(\Sp)$ and $\Gamma(\Sp)$ are closed under adjoints.

Let $\varepsilon:\Sp\to\FF$ be the scalar-part map, given by $\varepsilon(\alpha1+u):=\alpha$ for $\alpha\in\FF$
and $u\in V$. The symmetric bilinear form $b_\Sp$ on $\Sp$, given by
\[
 b_\Sp(x,y):=\varepsilon(x\circ y),\qquad x,y\in\Sp,
\]
satisfies
\begin{equation}\label{eq:trace-form}
 b_\Sp(\alpha1+u,\beta1+v)
 \stackrel{\eqref{eq:spin-product}}{=}\alpha\beta+b(u,v),
 \qquad \alpha,\beta\in\FF,\ u,v\in V.
\end{equation}
Testing against $1$ and against $V$ gives $\rad b_\Sp=\rad b$, so $b_\Sp$ is nondegenerate if and only if $b$ is.
For $x=\alpha1+u$ with $\alpha\in\FF$ and $u\in V$, and for $y,z\in\Sp$, we have
\begin{align*}
 b_\Sp(J_xy,z)
 &\stackrel{\eqref{eq:spin-product},\,\eqref{eq:trace-form}}{=}
 b_\Sp(\alpha y+b_\Sp(u,y)1+b_\Sp(1,y)u,z)\\
 &=\alpha b_\Sp(y,z)+b_\Sp(u,y)b_\Sp(1,z)+b_\Sp(1,y)b_\Sp(u,z).
\end{align*}
The last expression is symmetric in $y$ and $z$. Since $b_\Sp$ is symmetric, it follows that $b_\Sp(J_xy,z)=b_\Sp(y,J_xz)$.

Let $c$ be a symmetric bilinear form on an $n$-dimensional $\FF$-vector space $W$, where $n\ge1$. The \emph{Gram matrix} of $c$ in a basis $(w_1,\ldots,w_n)$ of $W$ is
\[
 G:=(c(w_i,w_j))_{1\le i,j\le n}\in M_n(\FF).
\]
The form $c$ is nondegenerate if and only if $G$ is invertible~\cite[4.3.7]{Voight}. Assume now that $c$ is nondegenerate. The \emph{adjoint} of $A\in\End_\FF(W)$ is the unique operator $A^\sharp\in\End_\FF(W)$ determined by
\[
 c(Ay,z)=c(y,A^\sharp z),\qquad y,z\in W.
\]
In column coordinates we have $c(y,z)=y^tGz$, so the defining identity is equivalent to $A^tG=GA^\sharp$, where $A$ and $A^\sharp$ also denote their matrices and the superscript $t$ denotes transposition. Hence
\begin{equation}\label{eq:adjoint-matrix}
 A^\sharp=G^{-1}A^tG.
\end{equation}

When $b$ is nondegenerate, the adjoint with respect to $b_\Sp$ satisfies $J_x^\sharp=J_x$ for every $x\in\Sp$.
Formula~\eqref{eq:adjoint-matrix} shows that taking adjoints reverses composition and preserves invertibility.
For $k\ge1$ and $x_1,\ldots,x_k\in\Sp$, the adjoint of $J_{x_1}\cdots J_{x_k}$ is therefore $J_{x_k}\cdots J_{x_1}$,
so both $\JMS(\Sp)$ and $\Gamma(\Sp)$ are closed under adjoints.

\subsection{Semigroups of linear operators}\label{subsec:linear}

We recall the relations of elementary transvections which we use in Proposition~\ref{prop:SL}. We also show that any
multiplicative semigroup of linear endomorphisms containing the special linear group is determined by the determinant values it attains and the ranks of its singular elements.

For a finite-dimensional $\FF$-vector space $W$, let $\SL(W)$ denote its \emph{special linear group}, consisting of the elements of $\GL(W)$ with determinant one.

Fix a basis $(w_0,\ldots,w_{d-1})$ of $W$, where $d:=\dim W\ge2$. For $i,j\in\{0,\ldots,d-1\}$, let $E_{ij}$ be the \emph{matrix unit} that sends $w_j$ to $w_i$ and the other basis vectors to zero. The matrix units satisfy
\begin{equation}\label{eq:units}
 E_{ij}E_{kl}=\delta_{jk}E_{il},
 \qquad i,j,k,l\in\{0,\ldots,d-1\},
\end{equation}
where the Kronecker delta $\delta_{jk}$ is $1$ for $j=k$ and $0$ otherwise. For distinct $i,j\in\{0,\ldots,d-1\}$ and $\tau\in\FF$, put
\[
 T_{ij}(\tau):=I+\tau E_{ij}.
\]
These operators have determinant one, and for $\tau\ne0$ they are the \emph{elementary transvections} in the chosen basis. For $i,j,l\in\{0,\ldots,d-1\}$ and $\sigma,\tau\in\FF$,
\begin{equation}\label{eq:root}
 \begin{aligned}
 T_{ij}(\sigma)T_{ij}(\tau)
 &\stackrel{\eqref{eq:units}}{=}T_{ij}(\sigma+\tau)
 &&\text{if }i\ne j,\\
 T_{ij}(\sigma)T_{jl}(\tau)T_{ij}(-\sigma)T_{jl}(-\tau)
 &\stackrel{\eqref{eq:units}}{=}T_{il}(\sigma\tau)
 &&\text{if }i,j,l\text{ are distinct}.
 \end{aligned}
\end{equation}
The first relation also yields $T_{ij}(\tau)^{-1}=T_{ij}(-\tau)$.

It is well known that $\SL(W)$ is generated as a semigroup by the elementary transvections (see~\cite[Chapter~III, 1.2.2]{Weibel2013}).

The following lemma generalizes the determinant and rank reductions in~\cite[v1, Proposition~4.3 and Lemma~4.4]{GKT-JMS}.

\begin{lemma}\label{lem:rank-determinant}
Let $W$ be a finite-dimensional $\FF$-vector space with $d:=\dim W\ge2$, and let $S\subseteq\End_\FF(W)$ be a multiplicative semigroup containing $\SL(W)$.
\begin{enumerate}[label=\textup{(\alph*)}]
\item Put $\mathcal D:=\{\det B:B\in S\cap\GL(W)\}$. Then
\begin{equation}\label{eq:det-fibres}
 S\cap\GL(W)=\{A\in\GL(W):\det A\in\mathcal D\}.
\end{equation}
\item If $S$ contains an operator of rank $r\in\{0,\ldots,d-1\}$, then it contains every operator of rank at most $r$.
\end{enumerate}
\end{lemma}

\begin{proof}
(a) Let $A\in\GL(W)$ with $\det A\in\mathcal D$ and choose $B\in S\cap\GL(W)$ with $\det B=\det A$. Then $B^{-1}A\in\SL(W)\subseteq S$, so $A=B(B^{-1}A)\in S$. The reverse inclusion follows from the definition of $\mathcal D$.

(b) Fix a basis $(w_0,\ldots,w_{d-1})$ of $W$. For $t\in\{0,\ldots,d-1\}$, let $D_t$ be the projection that
fixes the first $t$ basis vectors and sends the others to zero. Let $A\in\End_\FF(W)$ have rank $t$. Choose $Q\in\GL(W)$
so that $Qw_t,\ldots,Qw_{d-1}$ form a basis of $\ker A$. Then the vectors $AQw_i$, $0\le i<t$, form a basis of $\im A$, so we can choose $P\in\GL(W)$ with $Pw_i=AQw_i$ for $0\le i<t$. Thus $AQ=PD_t$. Since $t<d$, dividing $Pw_{d-1}$ by $\det P$ and $Qw_{d-1}$ by $\det Q$ does not change this equality. We may therefore assume that $P,Q\in\SL(W) \subseteq S$. The identities
\[
 A=PD_tQ^{-1} \qquad \text{and} \qquad D_t=P^{-1}AQ
\]
show that $A\in S$ if and only if $D_t\in S$.

If $S$ contains an operator of rank $r$, then $D_r\in S$. Assume $1\le t\le r$ and $D_t\in S$. Then the projection
that fixes $w_t$ and each $w_i$ with $i<t-1$ while sending all other basis vectors to zero has rank $t$ and therefore belongs to $S$. Composing it with $D_t$ gives $D_{t-1}\in S$. Descending induction completes the proof.
\end{proof}

\section{Proof of Theorem~\ref{thm:main}}\label{sec:semigroup}

As in the proof for matrix algebras~\cite[v2, Section~3]{GKT-JMS}, we first show that $\JMS(\Sp)$ contains $\SL(\Sp)$ by constructing elementary transvections on $\FF1\oplus U$ for nondegenerate planes $U\subseteq V$. The determinant and rank calculations then determine $\JMS(\Sp)$. Until the proof of Corollary~\ref{cor:fullness}, we assume $b$ is nondegenerate and $m\ge2$.

\subsection{The special linear group}\label{subsec:SL}

In proving that elementary transvections are contained in $\JMS(\Sp)$ we follow an approach similar to ~\cite[\S\S4.6--4.8]{GulamBrscic}. We first express the inverses of certain multiplication operators as words.

For $v\in V$ with $\kappa:=q(v)\notin\{0,1\}$, define
\begin{equation}\label{eq:swap-operator}
 A_v:=M_vM_{-\kappa^{-1}v}\in\Gamma(\Sp),
\end{equation}
where the multipliers are defined as in~\eqref{eq:normalized-multiplier}. Since $q(-\kappa^{-1}v)=\kappa^{-1}$, both factors are invertible by~\eqref{eq:normalized-det}. Their composition satisfies
\begin{equation}\label{eq:swap-action}
 \begin{aligned}
 A_v(1)&\stackrel{\eqref{eq:spin-product}}{=}(1-\kappa^{-1})v,
 & A_v(v)&\stackrel{\eqref{eq:spin-product}}{=}(\kappa-1)1,\\
 A_v|_{v^\perp}&\stackrel{\eqref{eq:spin-product}}{=}I_{v^\perp}.
 \end{aligned}
\end{equation}
\begin{lemma}\label{lem:cycle-inverse}
For every $v\in V$ with $q(v)\notin\{0,1\}$, one has $M_v^{-1}\in\Gamma(\Sp)$. Moreover, if $\FF$ is finite, then $q(v) \neq 1$ suffices, and in this case $\Gamma(\Sp)$ is a group.
\end{lemma}

\begin{proof}
If $\FF$ is finite, $\Gamma(\Sp)$ is a finite subsemigroup of $\GL(\Sp)$ containing $J_1$, and hence is a group, since
the inverse of each of its elements is a positive power of that element. By~\eqref{eq:normalized-det}, $M_v\in\Gamma(\Sp)$ whenever $q(v)\ne1$, so $M_v^{-1}\in\Gamma(\Sp)$.

Suppose now that $\FF$ is infinite and $v\in V$ satisfies $q(v)\notin\{0,1\}$. Extend $e_1:=v$ to an orthogonal basis
$(e_1,\ldots,e_m)$ of anisotropic vectors by Lemma~\ref{lem:quadratic-facts}(a). For $2\le i\le m$, at most two $\lambda\in\FF^\times$ satisfy $q(\lambda e_i)=1$, so we may rescale $e_2,\ldots,e_m$ to ensure $q(e_i)\notin\{0,1\}$ for $1\le i\le m$.

By~\eqref{eq:swap-action}, the operators $A_{e_i}$, $1\le i\le m$, interchange the lines $\FF1$ and $\FF e_i$
and fix the other basis vectors. Thus $C:=A_{e_1}\cdots A_{e_m}\in\Gamma(\Sp)$ permutes the basis lines in the cycle $\FF1,\FF e_m,\ldots,\FF e_1$. Let $\omega\in\FF^\times$ be the product of the nonzero entries of the matrix of $C$ in $(1,e_1,\ldots,e_m)$. In $m+1$ applications of $C$, each basis vector is multiplied once by each of these entries. Hence
\[
 C^{m+1}=\omega I,\qquad
 C^{-1}=J_{\omega^{-1}1}C^m\in\Gamma(\Sp).
\]
Since $e_1=v$, we obtain
\[
 M_v^{-1}\stackrel{\eqref{eq:swap-operator}}{=}
 M_{-q(v)^{-1}v}A_{e_2}\cdots A_{e_m}C^{-1}\in\Gamma(\Sp).
\]
\end{proof}

\begin{proposition}\label{prop:SL}
Suppose that $b$ is nondegenerate and $m\ge2$. For every nondegenerate plane $U\subseteq V$, the elements of
$\SL(\FF1\oplus U)$, extended by the identity on $U^\perp$, belong to $\Gamma(\Sp)$. In particular, $\SL(\Sp)\subseteq\Gamma(\Sp)$.
\end{proposition}

\begin{proof}
Fix a nondegenerate plane $U\subseteq V$ and put $W:=\FF1\oplus U$. By Lemma~\ref{lem:quadratic-facts}(a),
$\Sp=W\oplus U^\perp$. Since $\Gamma(\Sp)$ is a semigroup containing the identity,
\[
 G_U:=\{A\in\GL(W):A\oplus I_{U^\perp} \mkern1mu ,\,
 A^{-1}\oplus I_{U^\perp}\in\Gamma(\Sp)\}
\]
is a subgroup of $\GL(W)$, where $A\oplus I_{U^\perp}$ denotes the extension of $A$ by the identity on $U^\perp$.
By~\eqref{eq:spin-product}, for every $v\in U$, the operator $M_v$ preserves $W$ and fixes $U^\perp$ pointwise, so we also write $M_v$ for its restriction to $W$. By Lemma~\ref{lem:cycle-inverse} and the fact that $M_0=I$, we have $M_v\in G_U$ if $v=0$ or $q(v)\notin\{0,1\}$. Moreover, if $\FF$ is finite, the weaker condition $q(v) \neq 1$ suffices.

For each orthogonal basis $(e,f)$ of anisotropic vectors for $U$, put 
\[
\kappa:=q(e) \qquad  \text{and}  \qquad \nu:=q(f),
\]
and index the rows and columns of matrices relative to the basis $(1,e,f)$ of $W$ by $0,1,2$. We first show that we can always choose such a basis $(e,f)$ so that we also have $T_{21}(\theta)\in G_U$ for some $\theta\in\FF^\times$.

Suppose that $1\in q(U)$. Choose $e\in U$ with $q(e)=1$ and a nonzero vector $f$ in the nondegenerate line $U\cap e^\perp$. By rescaling $f$, we may assume that $\nu\ne3$ and, if $\FF$ is infinite, that $\nu\ne-1$ as well. Indeed, over an infinite field only finitely many rescaling factors are excluded. Over a finite field, if $\nu=3$, replace $f$ by $2f$, for which $q(2f)=12\ne3$ (if $\operatorname{char}(\FF)=3$, this would imply $\nu = 3=0$).

Since $q(e\pm f)=1+\nu\ne1$ and, if $\FF$ is infinite, $1+\nu\ne0$, both $M_{e+f}$ and $M_{-e+f}$ belong to $G_U$.
Thus their commutator
\[
 K:=M_{e+f}M_{-e+f}M_{e+f}^{-1}M_{-e+f}^{-1}
 \stackrel{\eqref{eq:J-matrix}}{=}
 \begin{bmatrix}
 1&0&0\\
 0&-1&0\\
 4\nu^{-1}&6\nu^{-1}-2&-1
 \end{bmatrix}
\]
belongs to $G_U$. Its square is the nonidentity transvection $T_{21}(4-12\nu^{-1})$, since $\nu\ne3$.

Suppose now that $1\notin q(U)$. By Lemma~\ref{lem:quadratic-facts}(b) applied to $U$, the form $q|_U$ is anisotropic. Thus, for any orthogonal basis $(e,f)$ of $U$, we have $\kappa,\nu,\kappa+\nu\notin\{0,1\}$. Consequently, $G_U$ contains the operators
\[
 R_\pm:=M_fM_{\pm e}M_{f\pm e}^{-1}
 \stackrel{\eqref{eq:J-matrix}}{=}
 I+\frac{\kappa}{1-\kappa-\nu}
 \begin{bmatrix}
 0&0&0\\
 0&0&0\\
 -1&\pm(1-\nu)&\nu
 \end{bmatrix}.
\]
These matrices differ only in the $(2,1)$-entry. Since row $1$ of $R_-$ is $(0,1,0)$, we obtain
\[
 R_+=T_{21}\left(\frac{2\kappa(1-\nu)}{1-\kappa-\nu}\right)R_-.
\]
Thus $R_+R_-^{-1}\in G_U$ is a nonidentity transvection.

In the basis chosen in each case, $T_{21}(\theta)\in G_U$ for some $\theta\in\mathbb F^\times$. For $\alpha\in\FF$ with $\kappa\alpha^2\ne1$, the operator
\[
 D_\alpha:=M_{\alpha e}M_{-\alpha e}
 \stackrel{\eqref{eq:J-matrix}}{=}
 \diag(1-\kappa\alpha^2,1-\kappa\alpha^2,1)
\]
belongs to $G_U$, where $\diag$ denotes the diagonal matrix with the indicated entries. Hence
\[
 D_\alpha^{-1}T_{21}(\theta)D_\alpha T_{21}(-\theta)
 =T_{21}(-\kappa\theta\alpha^2).
\]
Therefore $T_{21}(-\kappa\theta\alpha^2)\in G_U$ for every $\alpha\in\FF$, since for $\kappa\alpha^2=1$ this operator
is $T_{21}(-\theta)$. As in the proof of~\cite[v2, Lemma~3.1]{GKT-JMS}, we use the identity
\[
 \lambda=\left(\frac{\lambda+1}{2}\right)^2
 -\left(\frac{\lambda-1}{2}\right)^2,\qquad \lambda\in\FF.
\]
Since $G_U$ is a group, taking $\lambda=-\tau(\kappa\theta)^{-1}$ and using the first relation in~\eqref{eq:root} gives $T_{21}(\tau)\in G_U$ for every $\tau\in\FF$.

By~\eqref{eq:trace-form}, the decomposition $\Sp=W\oplus U^\perp$ is orthogonal for $b_\Sp$. The restriction of $b_\Sp$ to $W$ is nondegenerate, with Gram matrix $\diag(1,\kappa,\nu)$ in the basis $(1,e,f)$. For $A\in\GL(W)$, we thus have
$(A\oplus I_{U^\perp})^\sharp=A^\sharp\oplus I_{U^\perp}$, where the adjoint on $W$ is taken with respect to this restriction. Since $\Gamma(\Sp)$ is closed under adjoints and $(A^{-1})^\sharp=(A^\sharp)^{-1}$, the group $G_U$ is also closed under adjoints. In particular,
\[
 T_{21}(\tau)^\sharp
 \stackrel{\eqref{eq:adjoint-matrix}}{=}
 T_{12}(\nu\kappa^{-1}\tau),\qquad \tau\in\FF.
\]
It follows that the elements of $\SL(U)$, extended by the identity on $\FF1$, belong to $G_U$.

By Lemma~\ref{lem:quadratic-facts}(c) applied to $U$, we may now choose an orthogonal basis $(e,f)$ of anisotropic vectors with $q(f)\ne1$. We use the same notation $\kappa:=q(e)$, $\nu:=q(f)$ and take the transvections relative to the new basis $(1,e,f)$. By the preceding conclusion, $T_{21}(\tau),T_{12}(\tau)\in G_U$ for every $\tau\in\FF$. Since $\nu,\nu^{-1}\notin\{0,1\}$, both factors of $A_f$ in~\eqref{eq:swap-operator} restrict to elements of $G_U$. Retaining the notation $A_f$ for its restriction to $W$, we obtain
\[
 A_fT_{21}(\tau)A_f^{-1}
 \stackrel{\eqref{eq:swap-action}}{=}
 T_{01}((\nu-1)\tau),\qquad \tau\in\FF.
\]
As $\nu\ne1$, we have $T_{01}(\tau)\in G_U$ for every $\tau\in\FF$. Moreover,
\[
 T_{01}(\tau)T_{12}(1)T_{01}(-\tau)T_{12}(-1)
 \stackrel{\eqref{eq:root}}{=}T_{02}(\tau)\in G_U,
 \qquad \tau\in\FF.
\]
By~\eqref{eq:adjoint-matrix}, the adjoints of $T_{01}(\tau)$ and $T_{02}(\tau)$ are $T_{10}(\kappa^{-1}\tau)$ and
$T_{20}(\nu^{-1}\tau)$, respectively. Thus $G_U$ contains all elementary transvections on $W$, and hence $\SL(W)\subseteq G_U$.

Finally, choose an orthogonal basis $(e_1,\ldots,e_m)$ of anisotropic vectors of $V$ by Lemma~\ref{lem:quadratic-facts}(a).
Since $m\ge2$, every elementary transvection in the basis $(1,e_1,\ldots,e_m)$ is the extension by the identity of an elementary transvection on $\FF1\oplus\FF e_i\oplus\FF e_j$ for some $1\le i<j\le m$, where $\FF e_i\oplus\FF e_j$ is nondegenerate since $e_i,e_j$ are orthogonal and anisotropic. The preceding conclusion thus gives $\SL(\Sp)\subseteq\Gamma(\Sp)$.
\end{proof}

\subsection{Determinants and ranks}\label{subsec:det}

Since $\JMS(\Sp)$ contains $\SL(\Sp)$, Lemma~\ref{lem:rank-determinant} reduces its description to the determinants of invertible elements and the largest rank of a singular multiplier.

\begin{proposition}\label{prop:determinants}
One has $\{\det A:A\in\Gamma(\Sp)\}=\Delta_N$, where $\Delta_N$ is defined in~\eqref{eq:Delta}.
\end{proposition}

\begin{proof}
The set 
\[
\mathcal D:=\{\det A:A\in\Gamma(\Sp)\}
\]
contains $1$ and is closed under multiplication. For $\delta\in\mathcal D$ we have $J_{\delta^{-1}1}=\delta^{-1}I$, so
\[
 \delta^{-1}=\delta^m\det J_{\delta^{-1}1}\in\mathcal D.
\]
Thus $\mathcal D$ is a subgroup of $\FF^\times$.

If $\FF$ is finite, $q$ represents every scalar by Lemma~\ref{lem:finite-fields}, applied to a nondegenerate plane obtained by Lemma~\ref{lem:quadratic-facts}(a). The nonzero values of $1-q(v)$ for $v\in V$ therefore exhaust $\FF^\times$. Each of these scalars is both a norm value $N(1+v)$ and the determinant of an invertible $M_v$, so $\mathcal D=\FF^\times=\Delta_N$.

Suppose that $\FF$ is infinite. For $v\in V$ with $\rho:=q(v)\notin\{0,1\}$, both $M_v$ and $M_{\rho^{-1}v}$
are invertible by~\eqref{eq:normalized-det}. Taking the quotient of their determinants gives
\begin{equation}\label{eq:reciprocal-determinant}
 -\rho=\frac{1-\rho}{1-\rho^{-1}}
 \stackrel{\eqref{eq:normalized-det}}{=}
 \frac{\det M_v}{\det M_{\rho^{-1}v}}\in\mathcal D.
\end{equation}
Fix an anisotropic $e\in V$. For any $\lambda\in\FF^\times$, we can choose $\tau\in\FF^\times$ such that neither
$q(\tau e)$ nor $q(\lambda\tau e)$ equals $1$, since each equality excludes at most two scalars. Applying~\eqref{eq:reciprocal-determinant} to these two
vectors gives
$\lambda^2=q(\lambda\tau e)/q(\tau e)\in\mathcal D$. Thus $\mathcal D$ contains every nonzero square.

If $m$ is even, every $\lambda\in\FF^\times$ can be written as $\lambda=\lambda^{m+1}(\lambda^{-m/2})^2$. The first factor is $\det J_{\lambda1}$ and the second is a square, so $\mathcal D=\FF^\times=\Delta_N$.

Suppose that $m$ is odd. Since $N(\lambda1)=\lambda^2$ for $\lambda\in\FF^\times$, $\Delta_N$ also contains every nonzero square. For $\alpha\in\FF^\times$ and $v\in V$ with $N(\alpha1+v)\ne0$, formula~\eqref{eq:mult-determinant} shows that $J_{\alpha1+v}$ is invertible and its determinant differs from $N(\alpha1+v)$ by the square factor $\alpha^{m-1}$. Consequently, $N(\alpha1+v)\in\mathcal D$ and $\det J_{\alpha1+v}\in\Delta_N$. Since the invertible multipliers generate $\Gamma(\Sp)$ and all have nonzero scalar part, we obtain $\mathcal D\subseteq\Delta_N$.

For the reverse inclusion it remains to consider the nonzero norm values of vectors in $V$. Let $v\in V$ with $q(v)\ne0$. Choose $\tau\in\FF^\times$ with $q(\tau v)\ne1$. By~\eqref{eq:reciprocal-determinant},
\[
 N(v)=\tau^{-2}(-q(\tau v))\in\mathcal D.
\]
Thus $\Delta_N\subseteq\mathcal D$.
\end{proof}

\begin{proof}[Proof of Theorem~\textup{\ref{thm:main}}]
By Propositions~\ref{prop:SL} and~\ref{prop:determinants} and Lemma~\ref{lem:rank-determinant}(a),
\[
 \Gamma(\Sp)\stackrel{\eqref{eq:det-fibres}}{=}
 \{A\in\GL(\Sp):\det A\in\Delta_N\}.
\]
By Lemma~\ref{lem:rank-spectrum}, the largest rank attained by a singular multiplier is $\ell_q$. Every singular multiplication word has a singular factor and therefore rank at most $\ell_q$. Since $\ell_q<\dim\Sp$, Lemma~\ref{lem:rank-determinant}(b) implies that $\JMS(\Sp)$ contains every operator of rank at most $\ell_q$. This proves~\eqref{eq:JMS-exact}.

Since the determinant is a surjective homomorphism from $\GL(\Sp)$ onto $\FF^\times$, it follows that $\Gamma(\Sp) = \det^{-1}(\Delta_N)$ is normal in $\GL(\Sp)$ and $\GL(\Sp)/\Gamma(\Sp)\cong\FF^\times/\Delta_N$.
Since $N(\lambda1)=\lambda^2$ for all $\lambda\in\FF^\times$, $\Delta_N$ contains every nonzero square, so the quotient has
exponent at most two. For even $m$ we have $\Delta_N=\FF^\times$ by definition. If $q(v)=1$ for some
$v\in V$, then for every $\delta\in\FF^{\times}$ we have
\[
 N\left(\tfrac{\delta+1}{2}1+\tfrac{\delta-1}{2}v\right)
 \stackrel{\eqref{eq:norm-form}}{=}\delta.
\]
Thus $\Delta_N=\FF^\times$ in this case as well.
\end{proof}

\begin{proof}[Proof of Corollary~\textup{\ref{cor:fullness}}]
If $b$ is degenerate, $\Sp$ has the nonzero proper ideal $\rad b$, so fullness is impossible.

Suppose that $b$ is nondegenerate. For $m=0$, every endomorphism of $\FF1$ is multiplication by a scalar. For $m=1$, $\Sp$ is associative by the description in Section~\ref{subsec:spin}, so its multipliers are already closed under composition. They form a two-dimensional subspace of the four-dimensional algebra $\End_\FF(\Sp)$, since $x\mapsto J_x$ is linear and $J_x(1)=x$. Thus fullness fails for $m=1$.

For $m\ge2$, Theorem~\ref{thm:main} gives $\ell_q=m$ and $\Gamma(\Sp)=\GL(\Sp)$ whenever $m=2$ or $1\in q(V)$. This implies fullness. If $m\ge3$ and $1\notin q(V)$, the rank bound $\ell_q=2$ for singular elements excludes rank $m$. Finally, $1\in q(V)$ is equivalent to the existence of a nontrivial idempotent by Lemma~\ref{lem:division}.
\end{proof}

\section{Proof of Theorem~\ref{thm:additivity} and applications}
\label{sec:additivity}

To prove Theorem~\ref{thm:additivity}, we derive a relation between certain values of a zero-preserving Jordan multiplicative map from the Jordan identity in the target ring and use multiplication words to extend it to arbitrary pairs in $\Sp$. We then classify Jordan multiplicative maps between spin factors.

\subsection{Shift and interpolation}\label{subsec:transport}

We first reduce Jordan multiplicative maps to those that vanish at zero and show how multiplication words transport relations between their values. We then characterize the ordered pairs that can be sent to an arbitrary ordered pair by a multiplication word.

Let $\phi:\J\to\R$ be a Jordan multiplicative map between Jordan rings with products $\diamond$ and $\circ$, respectively. As in the proof of~\cite[v2, Theorem~1.1]{GKT-rigidity}, put $e:=\phi(0)$ and $\psi(x):=\phi(x)-e$ for $x\in\J$. Then $\psi(0)=0$. From $0\diamond x=0$ we obtain $e\circ\phi(x)=e$ for every $x\in\J$. In particular, $e^2=e$ and $e\circ\psi(x)=0$. By biadditivity,
\begin{equation}\label{eq:shift}
 \psi(x)\circ\psi(y)=\phi(x)\circ\phi(y)-e
 \stackrel{\eqref{eq:mult}}{=}\psi(x\diamond y),
 \qquad x,y\in\J.
\end{equation}
Conversely, if $\psi:\J\to\R$ is Jordan multiplicative with $\psi(0)=0$, and $e\in\R$ satisfies $e^2=e$ and $e\circ\psi(x)=0$ for every $x\in\J$, then
\[
 (e+\psi(x))\circ(e+\psi(y))
 =e+\psi(x)\circ\psi(y)\stackrel{\eqref{eq:mult}}{=}e+\psi(x\diamond y),
 \qquad x,y\in\J.
\]
Thus $e+\psi$ is Jordan multiplicative and takes the value $e$ at zero.

For $a\in\J$ and $r\in\R$, put $J_a(x):=a\diamond x$ for $x\in\J$ and $J_r^\R(s):=r\circ s$ for $s\in\R$. Given a multiplication word $A:=J_{a_1}\cdots J_{a_k}$ with $k\ge1$ and $a_1,\ldots,a_k\in\J$, put $B:=J_{\phi(a_1)}^\R\cdots J_{\phi(a_k)}^\R$. The map $B$ is additive by biadditivity of the product in $\R$. As in the proof of~\cite[v2, Lemma~3.2]{GKT-rigidity}, iterating~\eqref{eq:mult} gives the intertwining relation
\begin{equation}\label{eq:word-intertwining}
 \phi(Ax)=B\phi(x),\qquad x\in\J.
\end{equation}

\begin{lemma}\label{lem:pairs}
Suppose that $\rank b\ge2$ and either $b$ is nondegenerate or $1\in q(V)$. For $x_0,y_0\in\Sp$, the following are equivalent.
\begin{enumerate}[label=\textup{(\alph*)}]
\item For every $x,y\in\Sp$, there is $A\in\JMS(\Sp)$ with $Ax_0=x$ and $Ay_0=y$.
\item The elements $x_0,y_0$ are independent modulo $\rad b$.
\end{enumerate}
\end{lemma}

\begin{proof}
Put $Z:=\rad b$. Every multiplier preserves $Z$, so dependence modulo $Z$ persists under every multiplication word. Since $\dim(\Sp/Z)=1+\rank b\ge3$, one can choose $x,y\in\Sp$ with independent cosets. Thus \textup{(a)} implies \textup{(b)}.

Assume \textup{(b)} and let $x,y\in\Sp$. If $Z=\{0\}$, extend the map $x_0\mapsto x$, $y_0\mapsto y$ linearly by zero on a complement of the subspace spanned by $x_0$ and $y_0$. Its rank is at most two, so it belongs to $\JMS(\Sp)$ by~\eqref{eq:JMS-exact}.

Suppose that $Z\ne\{0\}$. Let $U\subseteq V$ be a complement of $Z$, $\A:=\FF1\oplus U$ the corresponding spin factor, and $\pi:\Sp\to\A$ the projection along $Z$. The form on $U$ is nondegenerate and $\dim U=\rank b\ge2$. Write $J_a^\A$ for multiplication by $a\in\A$ on $\A$. By \eqref{eq:spin-product}, the multiplier $J_a$ on $\Sp=\A\oplus Z$ acts as $J_a^\A$ on $\A$ and as multiplication by $\varepsilon(a)$ on $Z$.

Let $S$ be the subsemigroup of $\End_\FF(\A)$ generated by the $J_a^\A$ with $\varepsilon(a)\ne0$. It contains $\SL(\A)$ by Proposition~\ref{prop:SL}, since \eqref{eq:mult-determinant} forces every invertible multiplication word on $\A$ to have factors with nonzero scalar part. Since $Z\ne\{0\}$, the hypotheses give $1\in q(V)=q(U)$. Choose $u\in U$ with $q(u)=1$. Then $J_{1+u}^\A\in S$ has rank $\dim\A-1$ by Lemma~\ref{lem:rank-spectrum}(b). Thus $S$ contains every singular endomorphism of $\A$ by Lemma~\ref{lem:rank-determinant}(b). Moreover, if $C:=J_{a_1}^\A\cdots J_{a_k}^\A\in S$, where $k\ge1$ and $a_1,\ldots,a_k\in\A$ have nonzero scalar parts, the word $D:=J_{a_1}\cdots J_{a_k}$ satisfies
\begin{equation}\label{eq:lift-word}
 D(a+z)\stackrel{\eqref{eq:spin-product}}{=}C(a)+\lambda z,
 \qquad a\in\A,\ z\in Z,
\end{equation}
where $\lambda:=\prod_{i=1}^k\varepsilon(a_i)\in\FF^\times$.

Since $\pi(x_0),\pi(y_0)$ are linearly independent, the map $\pi(x_0)\mapsto1$, $\pi(y_0)\mapsto u$, extended linearly by zero on a complement of their span in $\A$, has rank two and belongs to $S$. By~\eqref{eq:lift-word}, there is a corresponding word $D_0\in\JMS(\Sp)$ satisfying $D_0x_0\in1+Z$ and $D_0y_0\in u+Z$.

Take $C\in\End_\FF(\A)$ sending $u$ to $\pi(x)$ and $1$ to $\pi(y)$, and vanishing on a complement of $\FF1\oplus\FF u$. Then $\rank C\le2<\dim\A$, so $C\in S$. Choose the corresponding word $D$ and scalar $\lambda$ as in~\eqref{eq:lift-word}, and set
\[
 z_0:=\lambda^{-1}(x-\pi(x)) \qquad \text{and} \qquad
 z_1:=\lambda^{-1}(y-\pi(y)).
\]
Then $z_0,z_1\in Z$, and for $B:=DJ_{1+z_1}J_{u+z_0}\in\JMS(\Sp)$ we have
\begin{align*}
 B1&\stackrel{\eqref{eq:spin-product}}{=}D(u+z_0)
 \stackrel{\eqref{eq:lift-word}}{=}\pi(x)+\lambda z_0=x,\\
 Bu&\stackrel{\eqref{eq:spin-product}}{=}D(1+z_1)
 \stackrel{\eqref{eq:lift-word}}{=}\pi(y)+\lambda z_1=y.
\end{align*}
Since $J_{u+z_0}$ vanishes on $Z$, so does $B$. The word $A:=BD_0$ therefore sends $x_0,y_0$ to $x,y$, respectively.
\end{proof}

\subsection{The additivity criterion}\label{subsec:proof-additivity}

We use Lemma~\ref{lem:pairs} to prove the sufficiency of condition~\textup{(iii)} in Theorem~\ref{thm:additivity}. When this condition does not hold, we construct nonadditive Jordan multiplicative self-maps of $\Sp$ vanishing at zero and show that no pair has the property in~\textup{(iv)}.

\begin{proof}[Proof of Theorem~\textup{\ref{thm:additivity}}]
Put $Z:=\rad b$.

\textup{(iii)} $\implies$ \textup{(iv)}.
By Lemma~\ref{lem:pairs}, the pairs in~\textup{(iv)} are precisely those independent modulo $Z$. Such pairs exist because
$\dim(\Sp/Z)=1+\rank b\ge3$.

\textup{(iii)} $\implies$ \textup{(i)}.
Let $\R$ be a Jordan ring and $\phi:\Sp\to\R$ be Jordan multiplicative. By~\eqref{eq:shift}, $\psi:=\phi-\phi(0)$
is Jordan multiplicative and $\psi(0)=0$. A complement of $Z$ in $V$ is nondegenerate and has dimension $\rank b\ge2$. Applying Lemma~\ref{lem:quadratic-facts}(c) to such a complement, we obtain orthogonal anisotropic vectors $u,v\in V$ with $q(v)\ne1$. Put $\kappa:=q(u)\in\FF^\times$, $\nu:=q(v)\in\FF^\times$ and $w:=1+v\in\Sp$. The multiplication rule~\eqref{eq:spin-product} gives $u^2=\kappa1$ and $w\circ u=u$, as well as
\[
 w^2=(1+\nu)1+2v \qquad \text{and} \qquad w^2\circ u=(1+\nu)u.
\]
Put $r:=\psi(u)$ and $s:=\psi(w)$ in $\R$. Then $r^2=\psi(\kappa1)$ and $r^2\circ r=\psi(\kappa u)$. Since multiplication by $w$ fixes both $u$ and $\kappa u$, we have $s\circ r=r$ and $s\circ(r^2\circ r)=r^2\circ r$. For additive maps $P,Q:\R\to\R$, write $[P,Q]:=PQ-QP$. By the Jordan identity~\eqref{eq:jordan-identity}, $[J_{a^2}^\R,J_a^\R]=0$ for every $a\in\R$. Since $(r+s)^2=r^2+2r+s^2$, expanding this commutator for $a=r+s$ and using the same identity for $a=r,s$ yields
\[
 [J_{r^2}^\R,J_s^\R]+2[J_r^\R,J_s^\R]+[J_{s^2}^\R,J_r^\R]=0.
\]
The first commutator vanishes at $r$, since $J_s^\R$ fixes both $r$ and $r^2\circ r$. Evaluating the remaining terms at $r$ gives
\begin{equation}\label{eq:mixed-jordan}
 s^2\circ r^2-r\circ(s^2\circ r)
 =2(s\circ r^2-r^2).
\end{equation}
By multiplicativity, we have
\[
s^2\circ r=\psi((1+\nu)u), \qquad s^2\circ r^2=\psi(\kappa w^2) \qquad
\text{and} \qquad s\circ r^2=\psi(\kappa w).
\]
Since $u\circ((1+\nu)u)=\kappa(1+\nu)1$, we obtain
\begin{equation}\label{eq:seed-additivity}
 \psi(\kappa w^2)-\psi(\kappa(1+\nu)1)
 \stackrel{\eqref{eq:mixed-jordan}}{=}
 2\left(\psi(\kappa w)-\psi(\kappa1)\right).
\end{equation}

Since $\kappa\ne0$ and $q(v)\ne0$, the elements $\kappa1$ and $\kappa v$ are independent modulo $Z$. For any $x,y\in\Sp$, Lemma~\ref{lem:pairs} gives a multiplication word $A$ such that $A(\kappa1)=x$ and $A(\kappa v)=y$. By linearity,
\[
 A(\kappa w)=x+y \qquad \text{and} \qquad A(\kappa w^2)=(1+\nu)x+2y.
\]
Applying the corresponding additive map $B$ in~\eqref{eq:word-intertwining}, with $\psi$ in place of $\phi$, to~\eqref{eq:seed-additivity}, we obtain
\begin{equation}\label{eq:transport}
 \psi((1+\nu)x+2y)-\psi((1+\nu)x)
 =2\left(\psi(x+y)-\psi(x)\right),\qquad x,y\in\Sp.
\end{equation}
Setting $x=0$ gives $\psi(2y)=2\psi(y)$ for all $y\in\Sp$. Thus the right-hand side of~\eqref{eq:transport} is
$\psi(2x+2y)-\psi(2x)$. For fixed $x\in\Sp$, put $a:=(1+\nu)x+2y$. As $y$ varies, $a$ runs through $\Sp$ since $2$ is invertible in $\FF$. Substitution gives
\[
 \psi(a+(1-\nu)x)-\psi(a)
 \stackrel{\eqref{eq:transport}}{=}
 \psi(2x)-\psi((1+\nu)x),\qquad a,x\in\Sp.
\]
Taking $a=0$ shows that the right-hand side is $\psi((1-\nu)x)$. Since $1-\nu\ne0$, the element $(1-\nu)x$ runs through $\Sp$ as $x$ varies. Thus $\psi$ is additive.

\textup{(i)} $\implies$ \textup{(ii)}. Take $\R:=\Sp$.

To prove \textup{(ii)} $\implies$ \textup{(iii)} and \textup{(iv)} $\implies$ \textup{(iii)}, suppose that \textup{(iii)} fails.

Assume first that $\rank b\le1$. Choose a complement $U$ of $Z$ in $V$ and let $\A:=\FF1\oplus U$ be the spin factor
of $b|_{U\times U}$. By~\eqref{eq:spin-product}, the projection $\pi:\Sp\to\A$ along $Z$ preserves the product.
Since $\dim U\le1$, $\A$ is associative by the description in Section~\ref{subsec:spin}. As $\A$ is also commutative,
$\phi(x):=\pi(x)^2$, $x\in\Sp$, defines a Jordan multiplicative self-map of $\Sp$ with $\phi(0)=0$. However,
\[
 \phi(1+1)=4\cdot1\ne2\cdot1=\phi(1)+\phi(1),
\]
so~\textup{(ii)} is false.

By~\eqref{eq:word-intertwining} applied to $\pi$, every multiplication word on $\Sp$ induces a word on $\A$,
which is a multiplier since $\A$ is associative. If~\textup{(iv)} holds for $x_0,y_0\in\Sp$, the surjectivity of $\pi$ implies that the linear map
\[
 \A\to\A\oplus\A,\qquad
 a\mapsto(a\circ\pi(x_0),a\circ\pi(y_0))
\]
is surjective, which is contrary to $0<\dim\A<\dim(\A\oplus\A)$.

Suppose now that $\rank b\ge2$, $Z\ne\{0\}$ and $1\notin q(V)$. We claim that
\begin{equation}\label{eq:off-radical}
 x\circ y\in Z\implies x\circ y=0,\qquad x,y\in\Sp\setminus Z.
\end{equation}
If $x=\alpha1+u$ with $\alpha\in\FF^\times$ and $u\in V$, then $N(x)=\alpha^2(1-q(\alpha^{-1}u))\ne0$, since $1\notin q(V)$. Thus $J_x$ is invertible by~\eqref{eq:mult-determinant} and maps $Z$ onto $Z$, acting there as multiplication by $\alpha$. If $y\notin Z$, it follows that $J_xy\notin Z$. By symmetry, if $x,y\notin Z$ and $x\circ y\in Z$, both scalar parts vanish. Their product then belongs to $\FF1\cap Z=\{0\}$.

Fix $z_0\in Z\setminus\{0\}$. Suppose \textup{(iv)} holds and take $x_0,y_0\in\Sp$ as in that condition. Then $x_0\notin Z$, since there is a multiplication word that sends $x_0$ to $1$ and every multiplier preserves $Z$. By~\eqref{eq:off-radical}, each $J_a$ with $a\in\Sp\setminus Z$ preserves $(\Sp\setminus Z)\cup\{0\}$. Thus a word $A\in\JMS(\Sp)$ with $Ax_0=z_0$ must include a factor $J_a$ with $a\in Z$. That factor has image in $Z$, so $\im A\subseteq Z$. In particular, no word sends $(x_0,y_0)$ to $(z_0,1)$, which contradicts \textup{(iv)}.

Define $\phi:\Sp\to\Sp$ by $\phi(x):=2x$ for $x\in Z$ and $\phi(x):=x$ otherwise. If both factors lie outside $Z$, then
$\phi$ fixes them and their product by~\eqref{eq:off-radical}. If $z\in Z$ and $y\in\Sp$, then $z\circ y\in Z$ and
$z\circ\phi(y)=z\circ y$, since $\phi(y)-y\in Z$ and $Z\circ Z=\{0\}$. Hence
\[
 \phi(z\circ y)=2(z\circ y)=\phi(z)\circ\phi(y).
\]
Thus $\phi$ is Jordan multiplicative and $\phi(0)=0$.
However,
\[
 \phi(1+z_0)=1+z_0\ne1+2z_0=\phi(1)+\phi(z_0).
\]
This excludes \textup{(ii)} and completes the proof of the equivalence of conditions~\textup{(i)}--\textup{(iv)}.

Now assume~\textup{(iii)} and let $\phi:\Sp\to\R$ be Jordan multiplicative into a Jordan ring $\R$. Put $e:=\phi(0)$ and
$\psi:=\phi-e$. By~\textup{(i)}, $\psi$ is additive, so Section~\ref{subsec:transport} gives the stated decomposition.
Conversely, the calculation after~\eqref{eq:shift} shows that every map of the stated form is multiplicative. Evaluating at zero determines $e=\phi(0)$ and hence $\psi$.

If $\psi\ne0$, then $K:=\ker\psi$ is an additive subgroup invariant under every multiplier and hence under every multiplication word. In particular, $J_{\lambda1}$ acts by multiplication by $\lambda$ for $\lambda\in\FF$, so $K$ is an $\FF$-linear subspace of $\Sp$. Also $1\notin K$, since $\psi(1)\circ\psi(x)=\psi(x)$ for $x\in\Sp$. If $x\in K\setminus Z$, choose $y\in\Sp$ such that $x,y$ are independent modulo $Z$, which is possible since $\dim(\Sp/Z)\ge3$. By Lemma~\ref{lem:pairs}, a multiplication word sends $x$ to $1$, contrary to $1\notin K$. Hence $K\subseteq Z$.

Conversely, let $K\subseteq Z$ be an $\FF$-linear subspace and choose a complement $U_K$ of $K$ in $V$. The linear projection $P_K:\Sp\to\Sp$ defined by
\[
 P_K(\alpha1+u+k):=\alpha1+u,\qquad
 \alpha\in\FF,\ u\in U_K,\ k\in K,
\]
fixes $1$ and has kernel $K$. Since $b(u+k,v+\ell)=b(u,v)$ for $u,v\in U_K$ and $k,\ell\in K$, linearity
and \eqref{eq:spin-product} give $P_K(x\circ y)=P_K(x)\circ P_K(y)$ for $x,y\in\Sp$.
\end{proof}

\begin{remark}\label{remark:2x2}
Let $I_2$ be the identity matrix and $E_{ij}$, $1\le i,j\le2$, the matrix units in $M_2(\FF)$. Put
\[
 B_1:=E_{11}-E_{22},\qquad B_2:=E_{12}+E_{21} \qquad \text{and} 
 \qquad B_3:=E_{12}-E_{21}.
\]
The matrices $I_2,B_1,B_2,B_3$ form a basis of $M_2(\FF)$. By~\eqref{eq:special-product} we have
\[
B_i\bullet B_j=0 \quad \text{for distinct } i,j\in\{1,2,3\}, \qquad B_1^2=B_2^2=I_2 \qquad \text{and} \qquad B_3^2=-I_2.
\]
Thus $M_2(\FF)^+$ is isomorphic to the spin factor on $\FF^3$ whose nondegenerate defining form has Gram matrix $\diag(1,1,-1)$ in the standard basis (see~\cite[Remark~4.5(3)]{ArandaDaza}).

This identification gives an alternative derivation of the initial additivity relation in~\cite[v2, Proposition~3.1]{GKT-rigidity}. Indeed, let $n\ge2$ and let $\psi:M_n(\FF)^+\to\R$ be a zero-preserving Jordan multiplicative map into a Jordan ring $\R$. By Theorem~\ref{thm:additivity}, $\psi$ is additive on the upper-left $2\times2$ corner, which is isomorphic to $M_2(\FF)^+$. In particular,
\[
 \psi(E_{11}+E_{22})=\psi(E_{11})+\psi(E_{22}),
\]
where $E_{11},E_{22}$ are the first two diagonal matrix units of $M_n(\FF)$. Since they are linearly independent, $\psi$ is additive by~\cite[v2, Lemma~3.2]{GKT-rigidity}.
\end{remark}

\subsection{Multiplicative maps between spin factors}\label{subsec:rigidity}

We use Theorem~\ref{thm:additivity} on the spin factor of a complement of $\rad b$ to recover a field embedding and a semilinear map compatible with the defining forms. We then determine the possible restrictions of the multiplicative map to the radical.

Suppose throughout this subsection that $\rank b\ge2$ and put $Z:=\rad b$. Let $W$ be a vector space (not necessarily finite-dimensional), over a field $\mathbb K$ of characteristic different from $2$, and let $c:W\times W\to\mathbb K$ be a symmetric bilinear form. The spin-factor construction~\eqref{eq:spin-product} also applies to $(W,c)$ without a finite-dimensionality assumption. Let $\mathcal T:=\mathbb K1'\oplus W$ be the resulting spin factor with unit $1'$. We use $\circ$ for both Jordan products.

Let $\sigma:\FF\to\mathbb K$ be a field embedding. An additive map $f:V\to W$ is \emph{$\sigma$-semilinear} if $f(\lambda v)=\sigma(\lambda)f(v)$ for all $\lambda\in\FF$ and $v\in V$. Let $T:V\to W$ be a $\sigma$-semilinear map satisfying
\begin{equation}\label{eq:semilinear-isometry}
 c(T(u),T(v))=\sigma(b(u,v)),\qquad u,v\in V.
\end{equation}
Define $L:\Sp\to\mathcal T$ by
\begin{equation}\label{eq:semilinear-form}
 L(\alpha1+v):=\sigma(\alpha)1'+T(v),
 \qquad \alpha\in\FF,\ v\in V.
\end{equation}
The map $L$ is additive, sends $1$ to $1'$ and preserves the product by~\eqref{eq:semilinear-isometry} and the $\sigma$-semilinearity of $T$. To describe the possible restrictions of a Jordan multiplicative map to $Z$, consider maps $g:Z\to W$ (not assumed additive) satisfying
\begin{equation}\label{eq:radical-map}
 \begin{aligned}
 g(\lambda z)&=\sigma(\lambda)g(z),
 &&\qquad \lambda\in\FF,\ z\in Z,\\
 c(g(z),g(z'))&=0,\qquad c(g(z),T(v))=0,
 &&\qquad z,z'\in Z,\ v\in V.
 \end{aligned}
\end{equation}

\begin{corollary}\label{cor:spin-maps}
A constant map is Jordan multiplicative if and only if its common value is idempotent. For a nonconstant map $\phi:\Sp\to\mathcal T$, Jordan multiplicativity holds if and only if there exist $\sigma$ and $T$ as above such that $\phi$ has one of the following two forms, depending on the structure of $\Sp$:
\begin{enumerate}[label=\textup{(\alph*)}]
\item If $Z=\{0\}$ or $\Sp$ has a nontrivial idempotent, then $\phi=L$ for $L$ defined in~\eqref{eq:semilinear-form}.
\item If $Z\ne\{0\}$ and $\Sp$ has no nontrivial idempotents, there exists $g:Z\to W$ satisfying~\eqref{eq:radical-map} such that $\phi$ agrees with $L$ on $\Sp\setminus Z$ and with $g$ on $Z$.
\end{enumerate}
In either case, the pair $(\sigma,T)$ is unique. The map $\phi$ is additive if and only if $\phi=L$. Moreover, $\phi$ is bijective if and only if both $\sigma$ and $T$ are bijective and the restriction $\phi|_Z$ is a bijection from $Z$ onto $T(Z)$.
\end{corollary}

\begin{proof}
A constant map with value $e\in\mathcal T$ is multiplicative exactly when $e^2=e$. Now suppose that $\phi:\Sp\to\mathcal T$
is nonconstant and Jordan multiplicative. Set $\psi:=\phi-\phi(0)$. By~\eqref{eq:shift}, $\psi$ is multiplicative and $\psi(0)=0$. Multiplicativity gives $\psi(1)^2=\psi(1)$ and $\psi(1)\circ\psi(x)=\psi(x)$ for $x\in\Sp$. Since $\psi$ is nonconstant, $\psi(1)\ne0$.

Choose a complement $U$ of $Z$ in $V$ and let $\A:=\FF1\oplus U$. The form $b|_{U\times U}$ is nondegenerate and $\dim U=\rank b\ge2$, so $\psi|_\A$ is additive by Theorem~\ref{thm:additivity}. For $x,y,z\in\A$ with respective vector parts $u,v,w\in U$, their \emph{associator} satisfies
\begin{equation}\label{eq:associator}
 (x\circ y)\circ z-x\circ(y\circ z)
 \stackrel{\eqref{eq:spin-product}}{=}b(u,v)w-b(v,w)u.
\end{equation}
The same calculation in $\mathcal T$ shows that all its associators lie in $W$. Choose an orthogonal basis of $U$
consisting of anisotropic vectors by Lemma~\ref{lem:quadratic-facts}(a), and fix one of its vectors $u_1$. For every vector $u$ of this basis, choose a different basis vector $h$. Then, for any $\lambda\in\FF$, the associator of $h,h,\lambda q(h)^{-1}u$ is $\lambda u$ by~\eqref{eq:associator}. Thus every vector of $U$ is a sum of associators. Since $\psi|_\A$ is a Jordan ring homomorphism, it follows that $\psi(U)\subseteq W$.

For $\lambda\in\FF$, we have $u_1\circ(\lambda q(u_1)^{-1}u_1)=\lambda1$. The images of both factors under $\psi$ lie in $W$, so $\psi(\lambda1)\in\mathbb K1'$. In particular, $\psi(1)=1'$, since it is a nonzero scalar idempotent. The relation $\phi(0)\circ\psi(1)=0$ from the beginning of Section~\ref{subsec:transport} now gives $\phi(0)=0$ and $\phi=\psi$. Since $\phi(\FF1)\subseteq\mathbb K1'$, there is a unique map $\sigma:\FF\to\mathbb K$ such that $\phi(\lambda1)=\sigma(\lambda)1'$ for all $\lambda\in\FF$. Since $\phi|_\A$ is a Jordan ring homomorphism and $\phi(1)=1'$, $\sigma:\FF\to\mathbb K$ is a field embedding.

Define $T:V\to\mathcal T$ by
\[
 T(v):=\phi(1+v)-1',\qquad v\in V.
\]
Since $\phi|_\A$ is additive, $T|_U=\phi|_U$ is additive and takes values in $W$. Applying $\phi$ to $u\circ v=b(u,v)1$ gives~\eqref{eq:semilinear-isometry} for $u,v\in U$.

For $z\in Z$ and $u\in U$, $(1+z)\circ u=u$, so $T(z)\circ T(u)=0$. Since $T(u_1)\ne0$ by~\eqref{eq:semilinear-isometry}, comparison of vector parts at $u=u_1$ shows that $T(z)\in W$. Comparison of scalar parts then gives $c(T(z),T(u))=0$ for all $z\in Z$ and $u\in U$. Applying $\phi$ to
\[
(1+z)\circ(1+z')=1+z+z', \qquad z,z'\in Z
\]
yields
\[
 T(z+z')=c(T(z),T(z'))1'+T(z)+T(z').
\]
Thus $c(T(z),T(z'))=0$ and $T|_Z$ is additive. Similarly, applying $\phi$ to $(1+u)\circ(1+z)=1+u+z$ gives
\begin{align*}
 T(u+z)&\stackrel{\eqref{eq:mult}}{=}
 \phi(1+u)\circ\phi(1+z)-1'\\
 &\stackrel{\eqref{eq:spin-product}}{=}T(u)+T(z),
 \qquad u\in U,\ z\in Z.
\end{align*}
Since $V=U\oplus Z$, the preceding identities show that $T$ takes values in $W$, is additive and satisfies~\eqref{eq:semilinear-isometry} on $V$.

For $v\in V\setminus Z$, the restriction of $b(v,\cdot)$ to $U$ is nonzero, since $b(v,z)=0$ for every $z\in Z$. Choose $w\in U$ such that $b(v,w)=1$. Then $v\circ w=1$ and $v\circ(1+w)=1+v$. Using the additivity of $\phi|_\A$, we get
\begin{align*}
 \phi(1+v)&\stackrel{\eqref{eq:mult}}{=}
 \phi(v)\circ\phi(1+w)
 =\phi(v)\circ(1'+\phi(w))
 =\phi(v)+\phi(v)\circ\phi(w)\\
 &\stackrel{\eqref{eq:mult}}{=}\phi(v)+1'.
\end{align*}
Consequently,
\begin{equation}\label{eq:complement-value}
 T(v)=\phi(v),\qquad v\in V\setminus Z.
\end{equation}
For $\lambda\in\FF^\times$ and $v\in V\setminus Z$, multiplicativity and~\eqref{eq:complement-value} give
\[
 T(\lambda v)\stackrel{\eqref{eq:complement-value}}{=}
 \phi((\lambda1)\circ v)
 \stackrel{\eqref{eq:mult}}{=}\sigma(\lambda)T(v).
\]
Applying this identity to $u_1+z$ and $u_1$ for $z\in Z$, and using the additivity of $T$, we obtain $T(\lambda z)=\sigma(\lambda)T(z)$. This equality also holds when $\lambda=0$, since $T(0)=0$. Thus $T$ is $\sigma$-semilinear.

Let $L$ be defined by~\eqref{eq:semilinear-form}. For $\alpha\in\FF^\times$ and $v\in V$, the identity $\alpha1+v=(\alpha1)\circ(1+\alpha^{-1}v)$ gives
\[
 \phi(\alpha1+v)
 \stackrel{\eqref{eq:mult}}{=}
 \sigma(\alpha)(1'+T(\alpha^{-1}v))
 =\sigma(\alpha)1'+T(v).
\]
Together with~\eqref{eq:complement-value}, this shows that $\phi=L$ on $\Sp\setminus Z$.

If $Z=\{0\}$ or $1\in q(V)$, Theorem~\ref{thm:additivity} says that $\phi$ is additive on all of $\Sp$. Then $\phi(z)=\phi(1+z)-1'=T(z)$ for all $z\in Z$, giving~\textup{(a)}.

Suppose now that $Z\ne\{0\}$ and $1\notin q(V)$. For $z\in Z$, the equality $\phi(z)^2=\phi(0)=0$ gives $\phi(z)\in W$. Indeed, if $\mu1'+w$ with $\mu\in\mathbb K$ and $w\in W$ has square zero, then $2\mu w=0$. If $\mu\ne0$, this forces $w=0$ and then $\mu^2=0$, a contradiction. Therefore, we can define $g:=\phi|_Z:Z\to W$. For $\lambda\in\FF$ and $z\in Z$, applying $\phi$ to $(\lambda1)\circ z=\lambda z$ gives $g(\lambda z)=\sigma(\lambda)g(z)$. Since $z\circ z'=0$ for $z,z'\in Z$, we have $c(g(z),g(z'))=0$. Finally, $(1+v)\circ z=z$ for $v\in V$ and $z\in Z$, so
\[
(1'+T(v))\circ g(z)=g(z) \qquad \text{and} \qquad c(T(v),g(z))=0.
\]
This proves~\eqref{eq:radical-map}.

Conversely, the map $L$ in~\textup{(a)} is a Jordan ring homomorphism and is nonconstant, since $L(0)=0$ and $L(1)=1'$.

For the converse in~\textup{(b)}, let $\phi$ agree with $L$ on $\Sp\setminus Z$ and with a map $g$
satisfying~\eqref{eq:radical-map} on $Z$. Taking $\lambda=0$ in~\eqref{eq:radical-map} gives
$g(0)=0$. Hence $\phi(0)=0$ and $\phi(1)=1'$, so $\phi$ is nonconstant. By~\eqref{eq:off-radical}, the product of two elements of $\Sp\setminus Z$ belongs to $\{0\}\cup\Sp\setminus Z$. Since $\phi$ agrees with $L$ on these elements and their product, it preserves their product.

For $x=\alpha1+v\in\Sp\setminus Z$ with $\alpha\in\FF$ and $v\in V$, and for $z\in Z$, we obtain
\begin{align*}
 \phi(x)\circ\phi(z)
 &=(\sigma(\alpha)1'+T(v))\circ g(z)
 \stackrel{\eqref{eq:radical-map}}{=}\sigma(\alpha)g(z)
 \stackrel{\eqref{eq:radical-map}}{=}g(\alpha z)\\
 &\stackrel{\eqref{eq:spin-product}}{=}\phi(x\circ z).
\end{align*}
For $z,z'\in Z$, the source product is zero, and $g(z)\circ g(z')=0$ by~\eqref{eq:radical-map}. Thus $\phi$ preserves the Jordan product in all cases, proving the converse.

The values $\phi(\alpha1)=\sigma(\alpha)1'$ for $\alpha\in\FF$ and $\phi(1+v)=1'+T(v)$ for $v\in V$ determine $\sigma$ and $T$. If $\phi$ is additive, then $\phi(z)=\phi(1+z)-1'=T(z)$ for $z\in Z$, so $\phi=L$. Conversely, $L$ is additive.

If $\phi$ is bijective, every $\mu1'$ with $\mu\in\mathbb K$ is in its image. The scalar part of $\phi(\alpha1+v)$ is $\sigma(\alpha)$ for all $\alpha\in\FF$ and $v\in V$, so $\sigma$ is surjective. The injectivity of $\sigma$ gives $\phi^{-1}(1'+W)=1+V$. Since $\phi(1+v)=1'+T(v)$, it follows that $T$ is bijective. Whenever $\sigma$ and $T$ are bijective, so is $L$. As $\phi=L$ on $\Sp\setminus Z$, the restriction of $\phi$ to $\Sp\setminus Z$ is a bijection onto $\mathcal T\setminus T(Z)$. Thus $\phi$ is bijective if and only if its restriction to $Z$ is a bijection from $Z$ onto $T(Z)$.
\end{proof}

The following example shows that a Jordan multiplicative map between spin factors need not be additive and may send nonzero radical elements outside the radical of the target form.

\begin{example}
Let $\FF=\RR$, $\mathbb K=\C$, and let $\sigma:\RR\to\C$ be the standard embedding. On $V:=\RR^3$ and $W:=\C^5$ take symmetric bilinear forms $b$ and $c$ with Gram matrices $\diag(-1,-1,0)$ and $\diag(-1,-1,1,1,0)$ in the standard bases, respectively. Denote the corresponding spin factors by $\Sp$ and $\mathcal T$. Write $(e_1,e_2,e_3)$ and $(f_1,\ldots,f_5)$ for the standard bases of $V$ and $W$, respectively. Then $\rank b=2$, $Z:=\rad b=\RR e_3$ and $1\notin q(V)$. Define $T:V\to W$ and $g:Z\to W$ by
\begin{align*}
 T\left(\sum_{j=1}^3\alpha_j e_j\right)
 &:=\sigma(\alpha_1)f_1+\sigma(\alpha_2)f_2,
 \qquad \alpha_1,\alpha_2,\alpha_3\in\RR,\\
 g(\lambda e_3)&:=\sigma(\lambda)(f_3+\mathrm i f_4),
 \qquad \lambda\in\RR,
\end{align*}
where $\mathrm i$ is the imaginary unit. The map $T$ is $\sigma$-semilinear and satisfies~\eqref{eq:semilinear-isometry}. Since $c(f_3+\mathrm i f_4,f_3+\mathrm i f_4)=1+\mathrm i^2=0$ and $f_3+\mathrm i f_4$ is orthogonal to $T(V)$, the map $g$ satisfies~\eqref{eq:radical-map}. By Corollary~\ref{cor:spin-maps}(b), the map $\phi$ agreeing with $L$ from~\eqref{eq:semilinear-form} on $\Sp\setminus Z$ and with $g$ on $Z$ is Jordan multiplicative. It is not additive, since
\[
 \phi(1+e_3)=1'\ne1'+f_3+\mathrm i f_4
 =\phi(1)+\phi(e_3).
\]
Moreover, $\rad c=\C f_5$, so $\phi(Z)\cap\rad c=\{0\}$ although $\phi(Z)\ne\{0\}$.
\end{example}

\section{Dependence on the base field}\label{sec:fields}

We characterize the fields over which fullness holds for every spin factor with nondegenerate $b$ and $m\ge2$ and, equivalently, shifted additivity holds whenever $\rank b\ge2$. We also describe the multiplication semigroups over the field of real numbers and $p$-adic fields.

\begin{corollary}\label{cor:field}
The following conditions on $\FF$ are equivalent:
\begin{enumerate}[label=\textup{(\roman*)}]
\item
For every spin factor $\Sp:=\Sp(V,b)$ over $\FF$ with $b$
nondegenerate and $\dim V\ge2$, the semigroup $\JMS(\Sp)$ is full.
\item Every nondegenerate quadratic form over an arbitrary three-dimensional $\FF$-vector space has a nontrivial zero.
\item Every nondegenerate quadratic form over an arbitrary two-dimensional $\FF$-vector space is universal.
\item For every spin factor $\Sp:=\Sp(V,b)$ over $\FF$ with $\rank b\ge2$ and every Jordan multiplicative map $\phi:\Sp\to\R$ into a Jordan ring $\R$, the shifted map $\phi-\phi(0)$ is additive.
\end{enumerate}
\end{corollary}

\begin{proof}
Throughout the proof, by $c$ we denote an arbitrary symmetric bilinear form on $V$ with the associated quadratic form $q_c$.

\textup{(i)} $\implies$ \textup{(ii)}.
Suppose that $c$ is nondegenerate and $m=3$. Let $\delta\in\FF^\times$ be the determinant of the Gram matrix of $c$ in a fixed basis of $V$. The form $(-\delta)^{-1}c$ is nondegenerate, so~\textup{(i)} applies to the spin factor $\Sp(V,(-\delta)^{-1}c)$. By Corollary~\ref{cor:fullness} and Lemma~\ref{lem:division}, the quadratic form $(-\delta)^{-1}q_c$ represents $1$. Accordingly, choose an anisotropic vector $v\in V$ with $q_c(v)=-\delta$ and extend it to an orthogonal basis $(v,u,w)$ by Lemma~\ref{lem:quadratic-facts}(a). The determinant of the Gram matrix of $c$ in this basis is $-\delta q_c(u)q_c(w)$. Since a change of basis multiplies the determinant of a Gram matrix by a nonzero square~\cite[(4.2.3)]{Voight}, there exists $\mu\in\FF^\times$ with $\mu^2=-q_c(u)q_c(w)$. Consequently, the nonzero vector $\mu u+q_c(u)w$ satisfies
\[
 q_c(\mu u+q_c(u)w)
 =q_c(u)\left(\mu^2+q_c(u)q_c(w)\right)=0,
\]
which proves~\textup{(ii)} (cf.~\cite[p.~202, proof of Theorem~2]{Kaplansky1953}).

\textup{(ii)} $\implies$ \textup{(iii)}.
Suppose that $c$ is nondegenerate and $m=2$. If $q_c$ is isotropic, it is universal by Lemma~\ref{lem:quadratic-facts}(b). Hence assume that $q_c$ is anisotropic and take $\lambda\in\FF^\times$. The quadratic form
\[
 (v,\tau)\mapsto q_c(v)-\lambda\tau^2,
 \qquad v\in V,\ \tau\in\FF,
\]
on $V\oplus\FF$ is nondegenerate, since $\lambda\ne0$, and therefore has a nontrivial zero $(v,\tau)$ by~\textup{(ii)}. As $q_c$ is anisotropic, $\tau\ne0$, so $q_c(\tau^{-1}v)=\lambda$. Thus $q_c$ is universal.

\textup{(iii)} $\implies$ \textup{(iv)}.
Suppose that $\rank b\ge2$. A complement of $\rad b$ in $V$ is nondegenerate and has dimension $\rank b$, so it contains a nondegenerate plane $U$ by Lemma~\ref{lem:quadratic-facts}(a). By~\textup{(iii)}, the quadratic form $q|_U$ represents $1$. Thus $1\in q(V)$, and Theorem~\ref{thm:additivity} gives \textup{(iv)}.

\textup{(iv)} $\implies$ \textup{(i)}. 
Suppose that $b$ is nondegenerate and $m\ge2$. Consider the quadratic form
\[
 (v,\tau)\mapsto q(v),\qquad v\in V,\ \tau\in\FF,
\]
on $V\oplus\FF$. Its associated symmetric bilinear form has rank $m$ and radical $\{0\}\oplus\FF$. By~\textup{(iv)},
shifted additivity holds for the corresponding spin factor. Since its defining bilinear form is degenerate,
Theorem~\ref{thm:additivity} shows that the quadratic form on $V\oplus\FF$ represents $1$, so $1\in q(V)$. Hence Lemma~\ref{lem:division} and Corollary~\ref{cor:fullness} give fullness of $\JMS(\Sp)$.
\end{proof}

Recall that a field is called a \emph{$C_1$ field} if every homogeneous polynomial of positive degree in more variables than its degree has a nontrivial zero over the field ~\cite[Definition~6.2.1]{GilleSzamuely}. Standard examples of $C_1$ fields include algebraically closed fields (since every homogeneous polynomial of positive degree in at least two variables has a nontrivial zero), finite fields (by the Chevalley--Warning theorem ~\cite[Theorem~6.2.6]{GilleSzamuely}), and function fields of algebraic curves over algebraically closed fields (by Tsen's theorem ~\cite[Theorem~6.2.8]{GilleSzamuely}, see also ~\cite{Lang}).

Recall also that, when $\mathbb{F}=\mathbb{R}$, the form $q$ is said to be \emph{negative definite} if $q(v)<0$ for every nonzero $v\in V$. For a prime $p$, let $\mathbb{Q}_p$ denote the field of $p$-adic numbers.

\begin{corollary}\label{cor:examples}
Suppose that $b$ is nondegenerate and $m\ge2$.
\begin{enumerate}[label=\textup{(\alph*)}]
\item If $\FF$ is a $C_1$ field, then the equivalent conditions of Corollary~\ref{cor:field} hold, and hence $\JMS(\Sp)$ is full.
\item If $\FF=\RR$, then $\JMS(\Sp)$ is full if and only if $m=2$ or $q$ is not negative definite. Moreover, $\Gamma(\Sp)=\GL(\Sp)$ unless $m$ is odd and $q$ is negative definite, in which case
\[
 \Gamma(\Sp)=\{A\in\GL(\Sp):\det A>0\}.
\]
\item If $\FF=\QQ_p$ for a prime $p$, then $\Gamma(\Sp)=\GL(\Sp)$. Fullness fails precisely when $m=3$, $q$ is anisotropic, and the negative of the determinant of a Gram matrix of $b$ is a square in $\QQ_p$. Such spin factors exist for every prime $p$.
\end{enumerate}
\end{corollary}

\begin{proof}
(a) If $\FF$ is a $C_1$ field, every nondegenerate quadratic form over a  three-dimensional $\FF$-vector space has a nontrivial zero, since in any basis it is given by a homogeneous polynomial of degree two in three variables. Thus Corollary~\ref{cor:field} applies. 

(b) Choose an orthogonal basis of $V$ consisting of anisotropic vectors using Lemma~\ref{lem:quadratic-facts}(a). If $q$ is not negative definite, it is positive on some basis vector, which can be rescaled to have quadratic value $1$. Thus $1\in q(V)$ if and only if $q$ is not negative definite. Lemma~\ref{lem:division} and Corollary~\ref{cor:fullness} give the stated criterion for fullness.

In view of Theorem~\ref{thm:main}, it remains to determine $\Gamma(\Sp)$ when $m$ is odd and $q$ is negative definite.
By~\eqref{eq:norm-form}, $N(\Sp)\subseteq[0,\infty)$, with equality since $N(\alpha1)=\alpha^2$ for $\alpha\in\RR$. Thus $\Delta_N$ is the multiplicative group of positive reals by~\eqref{eq:Delta}, and Theorem~\ref{thm:main} gives the
asserted description of $\Gamma(\Sp)$.

(c) A quadratic form representing a nonzero scalar also represents all its multiples by nonzero squares. It follows
from~\cite[Chapter~IV, \S\,2.2, Corollary to Theorem~6, item~\textup{(iv)}]{Serre} that every nondegenerate quadratic form over $\QQ_p$ of dimension at least four is universal.

Let $G$ be the Gram matrix of $b$ in a basis of $V$. By~\eqref{eq:norm-form}, the symmetric bilinear form associated
with $N$ has Gram matrix $\diag(1,-G)$ in the basis obtained by adjoining $1$ as the first vector. Thus $N$ is nondegenerate and is universal if $m$ is odd, since then $m+1\ge4$. It follows from~\eqref{eq:Delta} that $\Delta_N=\FF^\times$ for every $m\ge2$, so Theorem~\ref{thm:main} gives $\Gamma(\Sp)=\GL(\Sp)$.

By Lemma~\ref{lem:division} and Corollary~\ref{cor:fullness}, $\JMS(\Sp)$ is full if and only if $m=2$ or $1\in q(V)$.
Since $q$ is universal for $m\ge4$, fullness can fail only for $m=3$. In this case, an isotropic $q$ is universal by Lemma~\ref{lem:quadratic-facts}(b), whereas for anisotropic $q$ we have
\[
 \QQ_p^\times\setminus q(V)
 =\{-\det G\,\lambda^2:\lambda\in\QQ_p^\times\}
\]
by~\cite[Chapter~IV, \S\,2.2, Theorem~6\textup{(ii)} and Corollary, item~\textup{(iii)}]{Serre}.
Thus, for $m=3$, $q$ fails to represent $1$ if and only if $q$ is anisotropic and $-\det G$ is a square. This square condition is independent of the chosen basis, since a change of basis multiplies the determinant of the Gram matrix by a nonzero square.

For each prime $p$, choose $\alpha,\beta\in\QQ_p^\times$ such that the quadratic form on $\QQ_p^4$ given by
\[
 \xi_0^2-\alpha\xi_1^2-\beta\xi_2^2+\alpha\beta\xi_3^2,
 \qquad \xi_0,\xi_1,\xi_2,\xi_3\in\QQ_p,
\]
is anisotropic~\cite[Chapter~IV, \S\,2.3, Corollary to Theorem~7]{Serre}. Let $b$ be the symmetric bilinear form on $\QQ_p^3$ with Gram matrix $\diag(\alpha,\beta,-\alpha\beta)$ in the standard basis. By~\eqref{eq:norm-form}, the displayed form is the norm of $\Sp(\QQ_p^3,b)$. Since it is anisotropic, Lemma~\ref{lem:division} and Corollary~\ref{cor:fullness} show that this spin factor does not have full multiplication semigroup.
\end{proof}

\subsection*{Disclosure statement}
The authors declare that they have no competing interests.

\subsection*{Funding}
The second author was supported by the European Union -- NextGenerationEU through the National Recovery and Resilience Plan 2021--2026, Institutional Grants of the University of Zagreb Faculty of Science (IK IA 1.1.3. Impact4Math, PMF-CROFUND).

\subsection*{AI use disclosure}
During the preparation of the manuscript, the authors used OpenAI's ChatGPT (GPT-5.6, GPT-6.0, GPT-6.1 and GPT-6.2) and Anthropic's Claude (Opus 5.5) for literature searches, copyediting, proof checking and refinement of the mathematical exposition. The authors reviewed all AI-assisted material and take full responsibility for the final manuscript.

\end{document}